\documentclass[11pt,letterpaper]{amsart}
\usepackage[T1]{fontenc}
\usepackage{lmodern}
\usepackage{amssymb,mathtools}
\usepackage[expansion=false]{microtype}
\usepackage{tikz-cd}
\usepackage[hidelinks,unicode]{hyperref}
\usepackage{accsupp}
\hypersetup{pdftitle={The generalized Yau geometric conjecture in higher dimensions},pdfauthor={Zhiwen Liu, Stephen S.-T. Yau, Mingyi Zhang}}
\allowdisplaybreaks[2]
\theoremstyle{plain}
\newtheorem{theorem}{Theorem}
\newtheorem{corollary}[theorem]{Corollary}
\newtheorem{lemma}{Lemma}[section]
\newtheorem{proposition}[lemma]{Proposition}
\newtheorem{sectioncorollary}[lemma]{Corollary}
\theoremstyle{remark}
\newtheorem*{example}{Example}
\newcommand{\stag}[1]{\href{https://stacks.math.columbia.edu/tag/#1}{#1}}
\title[The generalized Yau geometric conjecture]{The generalized Yau geometric conjecture\\in higher dimensions}
\author{Zhiwen Liu}
\address[Zhiwen Liu]{Beijing Institute of Mathematical Sciences and Applications, Beijing 100084, China}
\email{liuzhiwen@bimsa.cn}
\author{Stephen S.-T. Yau}
\address[Stephen S.-T. Yau]{Department of Mathematical Sciences, Tsinghua University, Beijing 100084, China}
\email{yau@uic.edu}
\thanks{Yau is supported by the Tsinghua University Education Foundation fund (grant no.~042202008).}
\author{Mingyi Zhang}
\address[Mingyi Zhang -- Primary affiliation]{Center for Mathematics and Interdisciplinary Sciences, Fudan University, Shanghai 200433, China}
\address[Mingyi Zhang -- Secondary affiliation]{Shanghai Institute for Mathematics and Interdisciplinary Sciences (SIMIS), Shanghai 200433, China}
\email{mingyizhang@simis.cn}
\date{}
\begin{document}

\begin{abstract}
Let $X\subset\mathbb C^n$ be an isolated hypersurface singularity
of multiplicity $d$, with $n\ge4$. We prove that its Milnor number
$\mu$ and geometric genus $p_g$ satisfy
$\mu-(d-1)^n\ge n!\bigl(p_g-\binom dn\bigr)$, with equality precisely
when the projectivized tangent cone is smooth as a scheme.
For a general flag of linear sections $X_j$ in $j$ variables, we
bound the difference between the two sides from below by a positive
linear combination of $p_g(X_j)-\binom dj$ for $2\le j<n$, with
$p_g(X_2)=\delta(X_2)$. In positive characteristic we use logarithmic
differential operators and the Cartier isomorphism to compare two
constructions of pole classes. Two computations of the Euler
characteristic of the mapping cone yield the bound, with coefficients
expressed in terms of Eulerian numbers.
\end{abstract}

\maketitle

\noindent\textit{Use of AI.} The motivation for this work arose from discussions
among the authors. In developing the proofs, the authors used a generative
AI tool (AI) to help proposed some of the mathematical arguments. AI was
also used to check the arguments and to assist in drafting, revising, and
typesetting the manuscript. The authors have independently verified all the
mathematical arguments. The authors take full responsibility for the
mathematical content and exposition of this paper.

\section{Introduction}

Let $f\in\mathbb C\{x_1,\ldots,x_n\}$ vanish at the origin $o$
and have an isolated critical point there. Write
$f=f_d+f_{d+1}+\cdots$, where each $f_i$ is
homogeneous of degree $i$, $f_d\ne0$ and $d\ge2$. The hypersurface
germ $X=(f=0)$ has multiplicity $d$ and projectivized tangent cone
$V(f_d)\subset\mathbb P^{n-1}$. Write $\mu$ and $p_g$ for its
Milnor number and geometric genus.

For the affine cone over a smooth hypersurface of degree $d$ in
$\mathbb P^{n-1}$, the Hilbert series of the Jacobian algebra gives
$\mu=(d-1)^n$, and adjunction on the blowup of the vertex gives
$p_g=\binom dn$.
Teissier's inequality \cite{Teissier} (see \cite[Proposition~3.1]{YZuo})
gives $\mu\ge(d-1)^n$. The corresponding bound $p_g\ge\binom dn$
follows from the canonical trace on the first blowup. The generalized
Yau geometric conjecture compares the two excesses.

\begin{theorem}\label{main}
Let $X=(f=0)\subset(\mathbb C^n,o)$ be an isolated hypersurface
singularity of multiplicity $d$, with $n\ge4$. Then
\begin{equation}\label{eq:main}
 \mu-(d-1)^n\ \ge\ n!\left(p_g-\binom dn\right).
\end{equation}
Equality holds if and only if the hypersurface scheme
$V(f_d)\subset\mathbb P^{n-1}$ is smooth.
\end{theorem}

For $n=3$, Xu and Yau \cite[Theorem~A]{XY} proved $6p_g\le\mu-d+1$
for weighted homogeneous germs, with equality precisely for germs
right equivalent to homogeneous polynomials. In 1995 Yau
\cite[Conjecture~2.1]{YZ} conjectured \eqref{eq:main} with the same
equality criterion for weighted homogeneous germs in $n\ge3$ variables.
Yau and Zuo \cite[Theorems~A and~C]{YZuo} settled the case $p_g=0$,
and Fu, Yau and Zuo
\cite[Theorem~A]{FYZ} proved the weighted homogeneous case in full
by counting lattice points in a simplex.

In our earlier work \cite[Main Theorem~A]{LYZ} we proved that every
isolated hypersurface singularity in three variables satisfies
$6p_g\le\mu-d+1$, with equality if and only if the projectivized
tangent cone is smooth as a scheme. Since
$(d-1)^3-6\binom d3=d-1$, this is precisely \eqref{eq:main}
for $n=3$. We also treated several higher-dimensional cases
\cite[Theorems~6.1, 6.2 and~6.4]{LYZ}. Theorem~\ref{main} answers
Question~6.5 of that paper in all dimensions $n\ge4$.

Fu and Zuo \cite[Main Theorem]{FZ} have also proposed a proof for
$n\ge3$. In the range $n\ge4$ they compare ranks in a pole
filtration under Frobenius.

For $n\ge4$, Kerner and N\'emethi \cite[Theorem~1.3]{KN} proved
\eqref{eq:main} for Newton nondegenerate hypersurfaces with Newton
diagram a sufficiently large dilate of a fixed diagram. When
$V(f_d)$ has only isolated singularities, their bound includes the
sum of the Milnor numbers of these singularities on the right
of \eqref{eq:main}. We obtain this refinement for every $X$
with $\dim\operatorname{Sing}V(f_d)\le0$.

\subsection{General linear sections}
We can also bound the difference in \eqref{eq:main} in terms of
the genera of linear sections. Fix a general flag
$L_2\subset\cdots\subset L_n=\mathbb C^n$ with $\dim L_j=j$.
For $X_j=X\cap L_j$ define the excess genus
\[
 P_j=p_g(X_j)-\binom dj\qquad(2\le j\le n),
\]
taking $p_g(X_2)=\delta(X_2)$ for the plane curve section and
$\binom dj=0$ for $j>d$. In four variables the sectional bound
takes the form
\begin{equation}\label{eq:four}
 \mu+d-1\ \ge\ 24p_g(X)+12p_g(X_3)+2\delta(X_2).
\end{equation}
For general $n$, let $E(n,h)$ count permutations of $n$ letters with
exactly $h$ descents. Put
\begin{equation}\label{eq:coeff}
 c_{n,0}=n!,\qquad c_{n,1}=\frac{n-3}{2}\,n!,\qquad
 c_{n,i}=\sum_{l=i}^{n-2}\binom li E(n,l+1)
 \quad(2\le i\le n-2),
\end{equation}
except that we set $c_{4,2}=2$.

\begin{theorem}\label{cor:sectional}
Under the hypotheses of Theorem~\ref{main}, for a general flag we have
\begin{equation}\label{eq:sectional}
 \mu-(d-1)^n\ \ge\ \sum_{i=0}^{n-2}c_{n,i}P_{n-i}.
\end{equation}
\end{theorem}

The leading term $n!P_n$ gives the bound in Theorem~\ref{main}.
In terms of the genera, \eqref{eq:sectional} takes the form
\eqref{eq:four} for $n=4$. For $n\ge5$ it becomes
\begin{equation}\label{eq:genera}
 \mu\ \ge\ \binom{d-1}{n-2}
       +\sum_{i=0}^{n-2} c_{n,i}\,p_g(X_{n-i}).
\end{equation}

\subsection{The Durfee inequality and the spectral genus}
Durfee \cite[Conjecture~5.3]{Durfee} asked whether $6p_g\le\mu$ for
isolated complete intersection surface singularities. Kerner and
N\'emethi \cite{KN0} gave counterexamples in higher codimension.
For hypersurfaces K.~Saito \cite{KS} asked whether $n!p_g<\mu$
at an isolated singular point in $\mathbb C^n$ for $n\ge3$
(see \cite[Introduction, (1.1)]{EF}). Yau and Zhang
\cite[Theorem~1.2]{YZ} proved this for weighted homogeneous germs.
For $n=3$ see also J.~Liu \cite{JL} and Tang \cite[Corollary~5.4]{QT}.
In higher dimensions Du \cite[Theorem~1]{Du} has proposed a proof
via polar intersections and Frobenius coefficients. In that argument
a first difference of adjoint colengths yields the geometric genus
of a general hyperplane section \cite[Lemma~4 and Remark~5]{Du}. Tang's bound
for complete intersections \cite[Theorem~B]{TangW} specializes here
to $n!p_g(X)\le\mu(X)+\mu(X_{n-1})$. In \eqref{eq:sectional},
$\mu(X)$ is the only Milnor number and successive differences of
one Hilbert polynomial supply all the sectional terms.

For $n\ge4$ the multiplicity correction in Theorem~\ref{main}
gives the strict inequality $n!p_g<\mu$.

A suspension gives a related estimate for the spectral genus.
Let $T_s$ be the semisimple part of monodromy on
$\operatorname{Gr}^{n-1}_F H^{n-1}(\mathrm{Mil}_f,\mathbb C)$,
where $\mathrm{Mil}_f$ is the Milnor fiber and $F^\bullet$ the
Hodge filtration. Write its eigenvalues with multiplicities as
$\exp(2\pi i\lambda_j)$, $0\le\lambda_j<1$. Following Eriksson and
Freixas i Montplet \cite[\S2.1]{EF}, put
$\widetilde p_g(f)=\sum_j\lambda_j$. Theorem~\ref{main} gives a
multiplicity correction to \cite[Proposition~7.2]{EF}.

\begin{corollary}\label{cor:spectral}
Let $f$ have an isolated critical point in $\mathbb C^n$, $n\ge3$,
with $d=\operatorname{ord}_o f\ge2$. Let $k\ge1$ be an integer
satisfying $T_s^k=1$ and put $e=\min\{d,k+1\}$. Then
\[
 (n+1)!\,\widetilde p_g(f)
 \ \le\ \mu(f)-\frac{(e-1)^{n+1}-(n+1)!\binom e{n+1}}{k}
 \ <\ \mu(f).
\]
\end{corollary}
\begin{proof}
The suspension $h=f+z^{k+1}$ has multiplicity $e$ and Milnor
number $k\mu(f)$. By \cite[Lemma~7.1]{EF},
$p_g(h)=k\widetilde p_g(f)$. Apply \eqref{eq:main} in $n+1$
variables and divide by $k$. For the strict inequality, note that
$(b-1)^r>r!\binom br$ whenever $r\ge4$ and $b\ge2$. Indeed, if
$b\ge r$, the geometric mean of $b,b-1,\ldots,b-r+1$ is at most
$b-(r-1)/2<b-1$. If $b<r$, the binomial coefficient vanishes.
Apply this with $(r,b)=(n+1,e)$ for the suspension and, when
$n\ge4$, with $(r,b)=(n,d)$ for the strict Durfee inequality above.
\end{proof}

\subsection{Outline of the proof}

We first prove the sectional inequality. Section~\ref{sec:prelim}
gives a projective representative preserving the germ and its
general sections. On the first blowup we consider canonical forms
modulo those extending to a resolution. Section~\ref{sec:sections}
recovers the excess genera $P_j$ as successive forward differences
at zero of the Hilbert polynomial of this quotient.

To relate these genera to $\mu$, we reduce modulo $p$ and compare
differentiation of simple poles with Frobenius pullback.
Section~\ref{sec:transfer} bounds the extra cohomology along the
exceptional divisor. Section~\ref{sec:gauge} uses Cartier to construct
a comparison map that is an isomorphism off this divisor.
Section~\ref{sec:rr} computes the Euler characteristic of its cone
in two ways. A smoothing gives the term involving $\mu$, while
the local calculation supplies the cohomology terms needed to
control the negative twist.

Section~\ref{sec:end} pairs the two sums by remainders modulo $p$.
Volumes in the unit cube give the coefficients of
Theorem~\ref{cor:sectional}. Retaining $n!P_n$ gives the inequality
in Theorem~\ref{main}. In the equality case a jet estimate on the
cokernel forces $\operatorname{Sing}V(f_d)$ to be finite. The blowup
formula and the sectional inequality applied to the strict transform
then rule out each remaining singular direction.

\section{Notation and preliminaries}\label{sec:prelim}

\subsection{Local invariants and a projective representative}
Write $\mathcal O_n=\mathbb C\{x_1,\ldots,x_n\}$ with maximal ideal
$\mathfrak m$ and $J(f)=(\partial_{x_1}f,\ldots,\partial_{x_n}f)$.
We take the projectivized tangent cone with its scheme structure,
$\operatorname{Proj}\operatorname{gr}_{\mathfrak m}\mathcal O_{X,o}
=V(f_d)\subset\mathbb P^{n-1}$.
For $n\ge3$ and a resolution $g\colon Y\to X$ put
\[
 \begin{gathered}
 d=\max\{k:f\in\mathfrak m^k\},\qquad
 \mu=\dim_{\mathbb C}\mathcal O_n/J(f),\\
 p_g(X)=\dim_{\mathbb C}(R^{n-2}g_*\mathcal O_Y)_o .
 \end{gathered}
\]
For a reduced curve $C$ with normalization $\pi_C\colon\widetilde C\to C$,
$p_g(C)=\delta(C)=\dim_{\mathbb C}(\pi_{C*}\mathcal O_{\widetilde C}/
\mathcal O_C)_o$.

Write $h^i=\dim H^i$ when finite. For a bounded
complex $K$ on $T$ with coherent cohomology we use
$\mathcal H^i(K[q])=\mathcal H^{i+q}(K)$,
$\mathbb H^i(T,K)=H^i(R\Gamma(T,K))$ and, for proper support,
$\chi_T(K)=\sum_i(-1)^i\dim\mathbb H^i(T,K)$.

To compute Euler characteristics globally, we use the following
projective representative.

\begin{lemma}[Projective representative]\label{lem:projective-representative}
There is a hypersurface in $Z=\mathbb P^n$, smooth away from $o$,
whose equation on an affine chart $U\simeq\mathbb A^n$ at $o$ has
initial form $f_d$. For every flag $L_2\subset\cdots\subset L_n=\mathbb C^n$
in a nonempty Zariski open set, its restriction to each $L_j$ has
order $d$ and is analytically right equivalent to $f|_{L_j}$ at $o$.
\end{lemma}
\begin{proof}
By Teissier
\cite[Ch.~I, 1.3--1.5]{Teissier}, the restriction of $f$ to a general
$j$-plane through $o$ has an isolated critical point with Milnor
number $\mu^{(j)}(f)$. This holds simultaneously for $2\le j\le n$
on a nonempty Zariski open set of flags
$L_2\subset\cdots\subset L_n=\mathbb C^n$. We may also
assume $f_d|_{L_2}\ne0$, so that each restriction has order $d$.

Choose a common determinacy bound
\[
 N_0\ge\max\{d,1+\max_{2\le j\le n}\mu^{(j)}(f)\}.
\]
If $F$ has the same $N_0$-jet as $f$, so do their restrictions to
each $L_j$ in any such flag. Finite determinacy
\cite[Corollary~I.2.24(1)]{GLS} then gives analytic right equivalence
of $F|_{L_j}$ and $f|_{L_j}$.

Choose the chart $U$
and a homogeneous form of degree $r>N_0$ whose dehomogenization on
$U$ has this jet at $o$. Together with the degree-$r$ forms vanishing
to order at least $N_0+1$ at $o$, it spans a linear system with
base locus $\{o\}$. By Bertini a general member is smooth away
from $o$, and we can scale its equation to recover the prescribed jet.
\end{proof}

Write $X$ for this hypersurface, $f$ for its polynomial equation
on $U$, and $X_j$ for the corresponding projective linear section.
The invariants $\mu(X_j)$ and $p_g(X_j)$ refer to the germ at $o$.
We identify the algebraic and analytic geometric genera, including
$\delta(X_2)$, by relative GAGA \cite[Exp.~XII, 1.1 and Theorem~4.2]{SGA}.

Let $b\colon B\to Z$ be the blowup of $o$ with
exceptional divisor $E$, and let $H$ be the strict
transform of $X$. Take a projective log resolution
$\nu\colon Y\to H$ of the ideal of $E|_H$ that is an
isomorphism over $H\setminus E$ \cite[Corollary~B.3.6]{DFEM}.

Write $i_H\colon H\hookrightarrow B$ and $i_X\colon X\hookrightarrow Z$
for the inclusions and $b_X\colon H\to X$ for the blowup of $X$ at $o$.
Projection from $o$ induces
$q\colon B\to\mathbb P^{n-1}$.

\begin{figure}[htbp]
\centering
\BeginAccSupp{method=escape,Alt={The resolution Y maps to the strict transform H inside the blowup B. The maps from H to X and from B to Z commute with the inclusions. The map g is the composite from Y to X. The map rho is the composite from Y through H and B to the space of directions.}}%
\begin{tikzcd}[column sep=3.2em, row sep=3.2em]
Y \arrow[r,"\nu"]
  \arrow[dr,"g"']
  \arrow[rrr,bend left=26,"\rho"]
& H \arrow[r,hook,"i_H"]
    \arrow[d,"b_X"]
& B \arrow[r,"q"]
    \arrow[d,"b"]
& \mathbb P^{n-1} \\
& X \arrow[r,hook,"i_X"']
& Z
\end{tikzcd}%
\EndAccSupp{}
\caption{The resolution, the first blowup and projection from $o$.}
\end{figure}
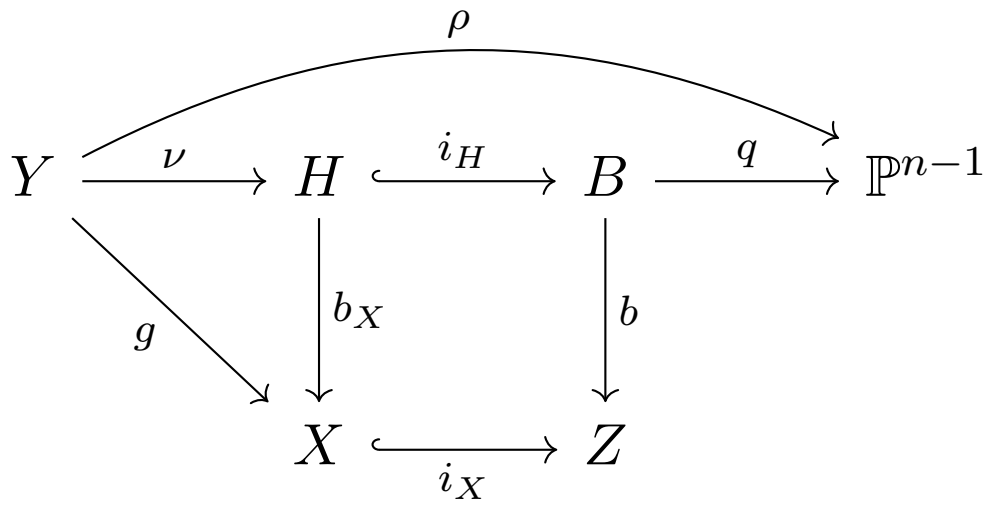

Thus $g=b_X\circ\nu$ and
$\rho=q\circ i_H\circ\nu$.
We also write $\nu$ and $g$ for their composites
with $i_H$ and $i_X$, respectively.

Put
\[
 A=-E,\qquad
 D'=\nu^*(E|_H)=\sum_\lambda e_\lambda D_\lambda,
 \qquad
 D=(D')_{\rm red}=\sum_\lambda D_\lambda.
\]
Here $D$ has simple normal crossings.
We use $A$ also for restrictions and pullbacks,
so $A|_Y=-D'$ and
$\mathcal O_E(A)=\mathcal O_{\mathbb P^{n-1}}(1)$.
Write $B_U=b^{-1}(U)$ and $Y_U=g^{-1}(U)$. For the chosen flag put
\[
 H_j=H\cap q^{-1}(\mathbb P(L_j)),\qquad
 Y_j=\rho^{-1}(\mathbb P(L_j)).
\]

\begin{lemma}[General sections]\label{lem:general-sections}
For a general flag, $H_j$ is the strict transform of $X_j$ and
$Y_j$ meets every stratum of $D$ transversely. The map $Y_j\to X_j$
is a resolution, and for $j=2$ it is the normalization.
\end{lemma}
\begin{proof}
Since $f_d|_{L_j}\ne0$, the total transform of $X_j$ has exceptional
multiplicity $d$, so its strict transform is $H_j$.
Kleiman's transversality theorem applied to $\rho$ on $Y$ and on
all intersections of the $D_\lambda$ gives smoothness of $Y_j$ of
dimension $j-1$ and the asserted transversality. In particular no
component of $Y_j$ lies in $D$, and $Y_j\to X_j$ is an isomorphism
away from $o$. For $j=2$ the fiber $Y_2\cap D$ is finite, so the
proper map $Y_2\to X_2$ is finite and hence is the normalization.
\end{proof}

On $B_U$ we have $q^*\mathcal O_{\mathbb P^{n-1}}(1)\simeq
\mathcal O_{B_U}(A)$. Thus hyperplanes in the space of directions
give a base-point-free system of class $A$.
We index sections by the ambient dimension $j$ and write
$m=j-1$ when suppressing the index, so $m=n-1$ on $X$.

\subsection{The blowup and canonical forms}

\begin{lemma}\label{lem:ambient}
Let $b\colon B\to Z$ be the blowup of a smooth $j$-fold at a point
$o$ with ideal $\mathfrak m_o$, where $j\ge2$. Then
\[
 b_*\mathcal O_B(kA)=\mathfrak m_o^{\max(k,0)},\qquad
 R^i b_*\mathcal O_B(kA)=0\quad(i>0,\ k\ge1-j).
\]
For $k=-j$ the only nonzero higher direct image is the residue
field at $o$ in degree $j-1$. Moreover $H=b^*X+dA$ and
$\omega_B=b^*\omega_Z\otimes\mathcal O_B((1-j)A)$.
\end{lemma}
\begin{proof}
\'Etale locally we may take $Z=\mathbb A^j$. The projection
$q\colon B=\operatorname{Tot}(\mathcal O_{\mathbb P^{j-1}}(-1))
\to\mathbb P^{j-1}$ is affine, with
$q_*\mathcal O_B(kA)=\bigoplus_{u\ge0}\mathcal O_{\mathbb P^{j-1}}(k+u)$.
The global sections are the polynomials vanishing to order at least
$\max(k,0)$ at $o$. As $k$ decreases, higher cohomology first occurs
at $k=-j$ in the summand $u=0$. The divisor identities follow from
$\operatorname{mult}_o X=d$ and $K_{B/Z}=(j-1)E$.
\end{proof}

We round divisors down coefficientwise and write $\{V\}=V-\lfloor V\rfloor$.
We identify sheaves on $H$ and $X$ with their direct images under
the inclusions $i_H$ and $i_X$.

\begin{lemma}\label{lem:kv}
For $t\ge0$ and $i>0$,
\[
 R^i\nu_*\omega_Y(-\lfloor tD'\rfloor)
 =R^ig_*\omega_Y(-\lfloor tD'\rfloor)=0 .
\]
For $m=\dim X\ge1$ the canonical trace satisfies
\begin{equation}\label{eq:tracelength}
 \operatorname{length}(\omega_X/g_*\omega_Y)=p_g(X).
\end{equation}
\end{lemma}
\begin{proof}
Choose $t'\in\mathbb Q_{\ge0}$ with
$\lfloor t'D'\rfloor=\lfloor tD'\rfloor$.
Since $A$ is $b$-ample, $L=-t'D'=t'\nu^*(A|_H)$ is
numerically trivial over $H$ and nef over $X$. Both maps
are birational on each component, so $L$ is big over both
targets. The support of $\lceil L\rceil-L=\{t'D'\}$ has
simple normal crossings. Relative Kawamata--Viehweg vanishing on
each component over the normalization of its image, followed by
finite pushforward, gives the vanishing since
$\lceil L\rceil=-\lfloor tD'\rfloor$.

To compute the colength of the trace, note first that the trace is
injective, being an isomorphism off $o$ with torsion-free source.
Let $K$ be the cone of
the unit $u\colon\mathcal O_X\to Rg_*\mathcal O_Y$.
Grothendieck duality identifies the dual of $u$ with the trace
$Rg_*\omega_Y\to\omega_X$ after cancelling the common shift $[m]$
of the dualizing complexes. The dual triangle and
vanishing at $t=0$ give
\[
\omega_X/g_*\omega_Y\simeq
\mathcal H^1 R\mathcal H\!om_X(K,\omega_X).
\]
Since $K$ is supported at $o$, each $\mathcal H^qK$ has finite
length. By local duality $\mathcal E\!xt_X^p(\mathcal H^qK,\omega_X)$
vanishes for $p\ne m$ and has the length of $\mathcal H^qK$ for $p=m$.
Thus only one term contributes in total degree $p-q=1$, namely
$\mathcal E\!xt_X^m(\mathcal H^{m-1}K,\omega_X)$.
For $m\ge2$, $\mathcal H^{m-1}K=R^{m-1}g_*\mathcal O_Y$.
For $m=1$, it is the normalization quotient
$g_*\mathcal O_Y/\mathcal O_X$. This proves
\eqref{eq:tracelength}.
\end{proof}

\subsection{Logarithmic forms and the link}
Write $\Omega_Y^r(\log D)$ for the sheaf of logarithmic $r$-forms
and put $\mathcal T_Y(-\log D)=\Omega_Y^1(\log D)^\vee$. We have
$\Omega_Y^m(\log D)=\omega_Y(D)$. The exterior derivative on meromorphic
forms preserves
$\Omega_Y^\bullet(\log D)(V)$ for any integral divisor $V$ supported on $D$.

\begin{lemma}\label{lem:link}
In characteristic zero, for $m=\dim X\ge2$ we have
$H^0(D,\mathcal O_D)=\mathbb C$ and, for $b>0$,
\[
 \begin{aligned}
 H^b(Y_U,\Omega_Y^r(\log D))&=0\qquad(r<m,\ r+b>m),\\
 h^b(Y_U,\omega_Y(D))&=\mathbf1_{\{b=m-1\}} .
 \end{aligned}
\]
\end{lemma}
\begin{proof}
Put $\mathcal L^r=\Omega_Y^r(\log D)|_{Y_U}$. The link of the
singularity is $\operatorname{Link}(X,o)=X\cap S_\varepsilon^{2m+1}$
for $0<\varepsilon\ll1$.
By Steenbrink \cite{St},
\begin{align*}
H^b(Y_U,\mathcal L^r(-D))&=0\qquad(r+b>m),\\
h^b(D,\mathcal L^r|_D)
&=\dim\operatorname{Gr}_F^r H^{r+b}(\operatorname{Link}(X,o),\mathbb C).
\end{align*}
Proper comparison for $D$ and $g$ \cite[Exp.~XII, Th.~4.2]{SGA}
identifies these local analytic calculations with the algebraic
ones over $U$, since the higher direct images are supported at $o$.
For $r+b>m$, the restriction sequence and the first vanishing
in degrees $b$ and $b+1$ give $H^b(Y_U,\mathcal L^r)\simeq H^b(D,\mathcal L^r|_D)$.
The latter vanishes for $b>m-1$ by dimension.
The link is a closed oriented $(2m-1)$-manifold and is
$(m-2)$-connected \cite[Theorem~5.2]{Milnor}.
For $r<m$, $b\le m-1$ and $r+b>m$, we have
$m+1\le r+b\le2m-2$.
The complementary degree $2m-1-r-b$ lies between $1$ and $m-2$.
Poincar\'e duality therefore gives $H^{r+b}(\operatorname{Link}(X,o),\mathbb C)=0$,
and the second formula gives the desired vanishing.
Taking $r=0$ in the second formula and using connectivity gives
$h^a(D,\mathcal O_D)=\mathbf1_{\{a=0\}}$ for $0\le a\le m-2$.
For $b>0$, Lemma~\ref{lem:kv}, adjunction and Serre duality
on the proper Gorenstein divisor $D$ give
\[
H^b(Y_U,\omega_Y(D))\simeq H^b(D,\omega_D)
\simeq H^{m-1-b}(D,\mathcal O_D)^\vee .
\]
The assertion follows from the calculation of $H^a(D,\mathcal O_D)$.
\end{proof}

\subsection{Logarithmic Cartier isomorphism and decomposition}\label{subsec:cartier}

We will need both the Cartier isomorphism for top forms and a
decomposition of the logarithmic de Rham complex with a divisor twist.
Let $Y$ be smooth of dimension $m$ over a perfect field $k$, and let
$D$ be a reduced simple normal crossings divisor. For an integral
divisor $V$ supported on $D$, put
\[
 K_V^\bullet=\bigl(\Omega_Y^\bullet(\log D)(V),d\bigr).
\]
The first step is to reduce the pole orders one component at a time.

\begin{lemma}\label{lem:pole}
If $c=\operatorname{coeff}_\Gamma V$ is invertible in $k$ for a component
$\Gamma$ of $D$, the quotient $K_V^\bullet/K_{V-\Gamma}^\bullet$ is exact.
In characteristic $p>0$, put $W=\lfloor V/p\rfloor$. Then the inclusion
$K_{pW}^\bullet\hookrightarrow K_V^\bullet$ is a quasi-isomorphism.
\end{lemma}
\begin{proof}
For the first assertion we give a local homotopy
(cf.~\cite[Lemma~4.1]{MS}). Write $D=(z_1\cdots z_s=0)$,
$\Gamma=(z_1=0)$ and $u=\prod_{i=1}^s z_i^{-c_i}$ for a frame of
$\mathcal O_Y(V)$, with $c_1=c$. For a logarithmic form $\alpha$,
\[
 d(u\alpha)=u\bigl(d\alpha-\textstyle\sum_i c_i\,d\log z_i\wedge\alpha\bigr).
\]
Contraction $\iota$ with
$z_1\partial_{z_1}$ preserves both twists. For a wedge $\theta$ of
the coordinate forms $d\log z_i$ ($i\le s$) and $dz_i$ ($i>s$),
Cartan's formula gives
\[
 (d\iota+\iota d)(uf\theta)=u(z_1\partial_{z_1}f-cf)\theta
\]
for every regular $f$. In the quotient the coefficient in the frame
$u$ is taken modulo $z_1$, so $-\iota/c$ contracts the quotient.

In characteristic $p$, write each coefficient as $v=pq+a$ with
$0\le a<p$. Increasing it from $pq$ to $v$ introduces only the
coefficients $pq+1,\ldots,pq+a$, all units in $k$. Composing the
resulting quasi-isomorphisms gives the inclusion for $pW$.
\end{proof}

\subsubsection{Frobenius and divisor twists.}
Assume $\operatorname{char}k=p>0$ for the rest of this subsection.
To separate the twist $pW$ from the differential, we express its
local generators as pullbacks under Frobenius.

Let $\sigma\colon k\to k$ be the automorphism $a\mapsto a^p$.
The absolute Frobenius of a $k$-scheme $T$ sends $h$ to $h^p$,
so it acts on constants by $\sigma$. Factoring it through the
base change by $\sigma$ gives the relative Frobenius, a $k$-morphism
\[
 F_T\colon T\longrightarrow T^{(1)}
       :=T\times_{\operatorname{Spec}k,\,\sigma}\operatorname{Spec}k .
\]
On an affine open with ring $R$ the corresponding map is
\[
 F_T^\sharp\colon R^{(1)}=R\otimes_{k,\sigma}k\longrightarrow R,
 \qquad h\otimes a\longmapsto a h^p .
\]
The $k$-algebra structure of $R^{(1)}$ comes from the second factor. Writing
$h'=h\otimes1$, we have $(ah)'=a^p h'$ and $F_T^\sharp(h')=h^p$
for $a\in k$.
We use $(1)$ also for the base change of morphisms, divisors and
sheaves, omitting it on divisors and sheaves when the base is clear.

The map $F_T$ is a universal homeomorphism, so $F_{T*}$ is exact.
For smooth $T$ of pure dimension $d_T$, the relative Frobenius is
finite locally free of rank $p^{d_T}$ \cite{Stacks}.
For a Cartier divisor $A$ and an ideal sheaf $I$ on a smooth $T$,
flatness and the formula for $F_T^\sharp$ give
\[
 F_T^*\mathcal O_{T^{(1)}}(A^{(1)})\simeq\mathcal O_T(pA),
 \qquad F_T^* I^{(1)}\simeq I^{[p]}:=(h^p\mid h\in I).
\]

On $F_{Y*}K_V^\bullet$ a local function $b$ on $Y^{(1)}$ acts
through $F_Y^\sharp b$. The differential is
$\mathcal O_{Y^{(1)}}$-linear since $d(F_Y^\sharp b)=0$.

\subsubsection{Frobenius coefficients and lifts modulo $p^2$.}
Let $U_0\subset Y$ be an open set with \'etale coordinates
$x_1,\ldots,x_m$. Each regular function $N\in\Gamma(U_0,\mathcal O_Y)$ has a unique expansion
\[
 N=\sum_{0\le\beta_i<p}x^\beta F_Y^\sharp(h'_\beta),
 \qquad h'_\beta\in\Gamma(U_0^{(1)},\mathcal O_{Y^{(1)}}).
\]
We call the $h'_\beta$ the Frobenius coefficients of $N$.
Cartier describes cohomology classes in terms of these coefficients.
For hypercohomology we also need a global splitting, for which we
use a lift modulo $p^2$.

Let $W(k)$ denote the ring of $p$-typical Witt vectors of $k$.
Since $k$ is perfect, the ring of Witt vectors of length two is
$W_2(k)=W(k)/p^2W(k)$, with residue field $k$ and square-zero maximal
ideal $pW_2(k)$. The Witt Frobenius $\widetilde\sigma=W_2(\sigma)$
acts on Witt coordinates by $(a_0,a_1)\mapsto(a_0^p,a_1^p)$ and
fixes $p$. A lift of $(Y,D)$ consists of a smooth $W_2(k)$-scheme
with a relative simple normal crossings divisor and an identification
of the special fiber with $(Y,D)$. Base change by $\widetilde\sigma$
then gives a lift of $(Y^{(1)},D^{(1)})$.

\subsubsection{Cartier isomorphism and Deligne--Illusie decomposition.}
\begin{lemma}[Cartier, Deligne--Illusie]\label{lem:di}
Let $Y$ be smooth of dimension $m$ over a perfect field $k$ of
characteristic $p>0$ and $D$ a reduced simple normal crossings
divisor on $Y$.
\begin{enumerate}
\item[\textup{(i)}] For every $r$ there is a canonical isomorphism
\[
 C^{-1}\colon\Omega_{Y^{(1)}}^r(\log D^{(1)})
 \xrightarrow{\ \sim\ }\mathcal H^r(F_{Y*}K_0^\bullet).
\]
\item[\textup{(ii)}] If $m<p$, a lift of $(Y^{(1)},D^{(1)})$ to
$W_2(k)$ determines an isomorphism in $D^b_{\mathrm{coh}}(Y^{(1)})$
\[
 F_{Y*}K_0^\bullet\simeq
 \bigoplus_{r=0}^m\Omega_{Y^{(1)}}^r(\log D^{(1)})[-r].
\]
\item[\textup{(iii)}] For an integral divisor $V$ supported on $D$,
\[
 \mathcal H^r(F_{Y*}K_V^\bullet)\simeq
 \Omega_{Y^{(1)}}^r(\log D^{(1)})(W^{(1)}),
 \qquad W=\lfloor V/p\rfloor .
\]
Under the hypotheses of \textup{(ii)}, the same twist occurs in
every summand of the decomposition.
For $V=0$, Cartier in top degree commutes with residue along
each component of $D$.
\end{enumerate}
\end{lemma}
\begin{proof}
We first describe the local calculation for \textup{(i)}. The monomials
$x^\beta$ with $0\le\beta_i<p$ form a basis over the Frobenius twist.
On affine space this follows by dividing each exponent by $p$.
The relative Frobenius square of an \'etale morphism is cartesian,
so the monomial basis pulls back to $U_0$.
In one variable $x'$ acts by $x^p$ and
\[
 d(x^j)=jx^{j-1}dx=jx^j\,d\log x \qquad(1\le j<p).
\]
The kernel is $k[x^p]$. Since all these $j$ are units in $k$, the
cokernel over $k[x']$ is freely generated by $[x^{p-1}dx]$ in the
ordinary complex and by $[d\log x]$ in the logarithmic complex at
the origin. These classes correspond to $dx'$ and $d\log x'$ on
the twist.

The inverse Cartier map $C^{-1}$ in \textup{(i)}
\cite[(4.2.1.1)]{DI} sends $h'$ to $h^p$ in degree zero
and is determined in positive degrees by exterior products of
\[
 dx_i'\longmapsto[x_i^{p-1}dx_i],\qquad
 d\log x_j'\longmapsto[d\log x_j]\quad ((x_j=0)\subset D).
\]
The brackets denote classes modulo exact forms. The two formulas
agree on $dx_j'=x_j'd\log x_j'$ since $x_j^p d\log x_j=x_j^{p-1}dx_j$.

For \textup{(ii)}, Deligne and Illusie split
$\tau_{<p}F_{Y*}K_0^\bullet$ for the chosen lift
\cite[Theorem~2.1 and \S4.2.3]{DI}. As $m<p$, this truncation
contains the entire complex.
Locally, the splitting can be seen by dividing the differential
of a Frobenius lift by $p$. For a smooth lift $\widetilde Y$ put
$M=\Omega^1_{\widetilde Y/W_2(k)}$. On an ordinary coordinate a
local lift of the relative Frobenius satisfies
$\widetilde F^\sharp(\widetilde x')=\widetilde x^p+pu$.
Its differential belongs to $pM$. Dividing by $p$ before reducing
gives
\[
 \frac1p\,d\widetilde F^\sharp(\widetilde x')\bmod p
       = x^{p-1}dx+d\bar u,\qquad \bar u=u\bmod p .
\]
Since $M$ is flat over $W_2(k)$, $\ker(p\colon M\to M)=pM$,
so any two quotients by $p$ agree modulo $p$. In a logarithmic
direction a compatible lift has the form $\widetilde x^p(1+pu)$,
and its divided logarithmic differential gives $d\log x+d\bar u$.
Thus both calculations recover the classes above modulo exact forms.

For \textup{(iii)}, the differential kills a meromorphic frame
pulled back from $\mathcal O_{Y^{(1)}}(W^{(1)})$.
Lemma~\ref{lem:pole} and the projection formula therefore give
\[
 F_{Y*}K_V^\bullet\simeq F_{Y*}K_{pW}^\bullet
 \cong F_{Y*}K_0^\bullet\otimes\mathcal O_{Y^{(1)}}(W^{(1)}).
\]
The first identification inverts a quasi-isomorphism in the derived
category. The second is an isomorphism of complexes.
Applying \textup{(i)} and, when the pair lifts and $m<p$,
\textup{(ii)} proves the twisted formulas.

For $r=m$ the resulting sheaf is
$\omega_{Y^{(1)}}(D^{(1)}+W^{(1)})$. To describe the map explicitly,
take $V=0$. In coordinates with $D=(x_1\cdots x_s=0)$ put
\[
 \eta=d\log x_1\wedge\cdots\wedge d\log x_s
          \wedge dx_{s+1}\wedge\cdots\wedge dx_m
\]
and let $\eta'$ be the corresponding form on $Y^{(1)}$.
All top forms are closed. Passing to the quotient by exact forms
and applying Cartier in degree $m$ gives the Frobenius trace
$\operatorname{Tr}_F$. In the expansion of $N$ above it selects
one coefficient,
\[
 \operatorname{Tr}_F(N\eta)=h'_\epsilon\eta',\qquad
 \epsilon_i=\begin{cases}0&i\le s,\\p-1&i>s.\end{cases}
\]
Indeed, every other monomial has an exact one-variable factor and
the remaining factors are closed. For $s>0$, taking the residue along $x_1=0$
restricts the coefficient to this divisor. Only terms with
$\beta_1=0$ survive, and their coefficients $h'_\beta$ restrict
to $x_1'=0$. The remaining exponent conditions are exactly those
for Cartier on the divisor. Thus Cartier commutes with residue.
\end{proof}

\section{Canonical forms on the first blowup}\label{sec:sections}

\subsection{The genera of general sections}
Throughout this section we work in characteristic zero over $U$.
We write $B,H,Y$ and their sections for their restrictions to $U$.
We first express $P_j$ as the dimension of the space of sections
of a quotient sheaf on $H_j$. We then recover all the $P_j$ by
successive differences of a single Euler characteristic.

The trace $\nu_*\omega_Y\to\omega_H$ is an isomorphism off $E$ and
is injective by torsion-freeness. For $0\le a<1$ put
\[
 M_a=\nu_*\omega_Y(-\lfloor aD'\rfloor),\qquad
 F_a=\omega_H/M_a,\qquad G_a=M_0/M_a .
\]
The quotient $G_a$ measures the additional condition of vanishing
along $\lfloor aD'\rfloor$.

The two quotients have proper support in $H\cap E$, since $\nu$ is
an isomorphism away from $E$ and $D'$ lies over $E$.
For $2\le j\le n$ write $\nu_j\colon Y_j\to H_j$ for the
restriction of $\nu$ and $D'_j=D'|_{Y_j}$. The same definitions on
$H_j$ give $M_{a,j},F_{a,j},G_{a,j}$. For $l\in\mathbb Z$ set
\[
 T_j(a)=h^0(F_{a,j}),\qquad J_j(a)=h^0(G_{a,j}),\qquad
 Q_{a,j}(l)=\chi(F_{a,j}(lA)).
\]
We use Euler characteristics to take successive differences in $l$
even for negative twists.

\begin{lemma}\label{lem:yau-sectional-defects}
For every $0\le a<1$ and $2\le j\le n$, the sheaves $F_{a,j}$ and
$G_{a,j}$ have no higher cohomology, and the trace image $M_{a,j}$
is independent of the resolution. The functions $T_j$ and $J_j$
are right-continuous step functions with $T_j(0)=P_j$ and
$T_j(a)=P_j+J_j(a)$. For every $l\in\mathbb Z$,
\begin{equation}\label{eq:flags}
 Q_{a,j}(l)=\sum_{i=0}^{j-2}\binom li T_{j-i}(a),
\end{equation}
where $\binom l0=1$ and $\binom li=l(l-1)\cdots(l-i+1)/i!$ for $i>0$.
\end{lemma}

\begin{proof}
The step functions come from the finitely many coefficients
$\lfloor ae_\lambda\rfloor$, each right-continuous in $a$.
We first compute the contribution of the blowup to $p_g(X_j)$.
Fix $j$, omit the section indices and put $k=\max\{d-j+1,0\}$.
By Lemma~\ref{lem:ambient},
\[
 \omega_B=b^*\omega_Z\otimes\mathcal O_B((1-j)A),\qquad
 \omega_B(H)=b^*(\omega_Z(X))\otimes\mathcal O_B((d-j+1)A).
\]
Both exponents are at least $1-j$. Thus the two sheaves are
$b_*$-acyclic and the residue sequence pushes forward to
\[
 0\longrightarrow\omega_Z\longrightarrow
 \mathfrak m_o^k\omega_Z(X)\longrightarrow b_*\omega_H\longrightarrow0,
 \qquad R^ib_*\omega_H=0\quad(i>0).
\]
In a local frame for $\omega_Z(X)$ the first map is multiplication by
$f$. Thus $b_*\omega_H=\mathfrak m_o^k\omega_X$ inside $\omega_X$.

Since $f\in\mathfrak m_o^k$, a local frame of $\omega_X$ identifies
the quotient $\omega_X/b_*\omega_H$ at $o$ with
$\mathcal O_{Z,o}/\mathfrak m_o^k$. For $k>0$ the monomials of
degree less than $k$ in $j$ variables give a basis of size
$\binom{k+j-1}j$. For $k=0$ the quotient vanishes and $d<j$.
Hence
\[
 \operatorname{length}(\omega_X/b_*\omega_H)
 =\operatorname{length}(\mathcal O_{Z,o}/\mathfrak m_o^k)=\binom dj .
\]

For the contribution of the resolution, Lemma~\ref{lem:kv}
and Leray give $R^i b_*M_a=0$ for $i>0$, since the higher direct
images of $\omega_Y(-\lfloor aD'\rfloor)$ vanish under both $\nu$
and $g$. Thus $b_*F_0=b_*\omega_H/g_*\omega_Y$ is supported at $o$.
Subtracting the length just computed from \eqref{eq:tracelength} gives
\[
 h^0(F_0)=\operatorname{length}(b_*\omega_H/g_*\omega_Y)
          =p_g(X_j)-\binom dj=P_j.
\]
The sequences defining $F_a$ and $G_a$ now give vanishing of their
higher direct images under $b$, hence of their higher cohomology over
the affine base. In particular $H^1(G_a)=0$, so taking sections in
$0\to G_a\to F_a\to F_0\to0$ gives $T_j(a)=P_j+J_j(a)$.

We now compare consecutive members of the flag. For $j>2$ the next
hyperplane cuts divisors of class $A$ on $H_j$ and $Y_j$ over $U$.
By the transversality in Lemma~\ref{lem:general-sections},
$\lfloor aD'_j\rfloor|_{Y_{j-1}}=\lfloor aD'_{j-1}\rfloor$.
Put $\mathcal A_{a,j}=\omega_{Y_j}(-\lfloor aD'_j\rfloor)$. By adjunction
the restriction sequence is
\[
 0\to\mathcal A_{a,j}(-A)\to\mathcal A_{a,j}\to
 \omega_{Y_{j-1}}(-\lfloor aD'_{j-1}\rfloor)(-A)\to0 .
\]
The higher direct images of the first term vanish by
Lemma~\ref{lem:kv} and the projection formula. Pushing forward
by $Y_j\to H_j$ and applying adjunction on $H_j$ gives
\[
 M_{a,j}|_{H_{j-1}}\simeq M_{a,j-1}(-A),\qquad
 \omega_{H_j}|_{H_{j-1}}\simeq\omega_{H_{j-1}}(-A).
\]

The restricted trace agrees off $E$ with the trace for the section.
The target $\omega_{H_{j-1}}(-A)$ is torsion-free and no component of
$H_{j-1}$ lies in $E$, so the maps agree everywhere. Taking cokernels
gives $F_{a,j}|_{H_{j-1}}\simeq F_{a,j-1}(-A)$.
For the generic flag the next hyperplane avoids the associated
points of the finitely many $F_{a,j}$. Multiplication by its equation
is therefore injective on each $F_{a,j}$. Twisting the resulting
restriction sequence by $(l+1)A$ gives
\begin{equation}\label{eq:restrict}
 0\to F_{a,j}(lA)\to F_{a,j}((l+1)A)
       \to F_{a,j-1}(lA)\to0 .
\end{equation}

We check that \eqref{eq:restrict} holds on one open set of flags
for all $a$ and $l$. Over the flag space in Lemma~\ref{lem:projective-representative},
spread out the sequences for $l=0$ and the finitely many divisors
$\lfloor aD'_j\rfloor$. By generic freeness we may shrink
the base so that the sheaves, their higher direct images and the
cokernels are flat over it.

Indeed, work over an affine open of the parameter space.
Above any affine open of the target, a finite affine cover computes
the direct images by a bounded \v Cech complex whose terms and
cohomology are flat over the parameter ring. Tensoring with a residue field
thus commutes with cohomology and gives the \v Cech complex of the
fiber. Flatness of the cokernels preserves exactness. Tensoring with
$\mathcal O(lA)$ now gives every integer twist on the same open set.

Taking Euler characteristics in \eqref{eq:restrict} gives
$\Delta Q_{a,j}(l)=Q_{a,j-1}(l)$ with
$\Delta Q(l)=Q(l+1)-Q(l)$. Finite support makes $Q_{a,2}$ constant.
The right side of \eqref{eq:flags} has the same difference by
$\Delta\binom li=\binom l{i-1}$ for $i\ge1$, and the same value
$T_j(a)$ at $l=0$. Induction on $j$ proves the identity, since a
difference and an initial value determine a function on $\mathbb Z$
in both directions.
In particular, $T_j(a)=(\Delta^{n-j}Q_{a,n})(0)$. Taking $a=0$
recovers $P_j$ for every member of the general flag.

Finally, to compare two resolutions, take a common log resolution
and let $\pi\colon\widetilde Y\to Y$ be either projection. Write
$K_{\widetilde Y/Y}=K_{\widetilde Y}-\pi^*K_Y$.
Pullback of a logarithmic volume form has at most simple poles along
$(\pi^*D)_{\rm red}$. On a component with coefficient $b>0$ in
$\pi^*D$, the coefficient of $\pi^*\{aD'\}$ is strictly less than $b$.
Together these give
\[
 K_{\widetilde Y/Y}\ge
 \pi^*D-(\pi^*D)_{\rm red}\ge\lfloor\pi^*\{aD'\}\rfloor .
\]
Thus $P=K_{\widetilde Y/Y}-\lfloor\pi^*\{aD'\}\rfloor$ is effective.
It is exceptional since it has coefficient zero on every strict
transform. Normality of $Y$ gives $\pi_*\mathcal O_{\widetilde Y}(P)=\mathcal O_Y$.
Using $\lfloor a\pi^*D'\rfloor=\pi^*\lfloor aD'\rfloor+
\lfloor\pi^*\{aD'\}\rfloor$ and projection yields
\[
 \pi_*\omega_{\widetilde Y}(-\lfloor a\pi^*D'\rfloor)
       =\omega_Y(-\lfloor aD'\rfloor).
\]
The identification is the identity on the common smooth open set,
hence respects the trace images.
\end{proof}

\begin{example}
A special hyperplane can make \eqref{eq:four} fail. Take
\[
 f=f_3+xyw^2+z^6,\qquad f_3=x^3+y^3+z^2w+w^3 .
\]
In $S=\mathbb C[x,y,z,w]$ the Jacobian ideal
$J(f_3)=(x^2,y^2,zw,z^2+3w^2)$ is a complete intersection.
The initial forms of the partial derivatives of $f$ therefore give
$\operatorname{gr}_{\mathfrak m}(\mathcal O_4/J(f))\simeq S/J(f_3)$,
of Hilbert series $(1+T)^4$. Thus $\mu=16$. Since $V(f_3)$ is
smooth, the first blowup resolves $X$, so $F_0=0$ and
$p_g(X)=\binom34=0$.

The section $w=0$ has equation $x^3+y^3+z^6=0$. Its only singular
tangent direction is $[0:0:1]$. In the chart $(x,y,z)=(tu,tv,t)$
the strict transform $u^3+v^3+t^3=0$ is a cone over a smooth cubic,
of geometric genus one at the vertex. Hence the quotient $F_0$
for this surface has length one by \eqref{eq:tracelength}.
The first blowup calculation in Lemma~\ref{lem:yau-sectional-defects}
therefore gives $p_g(X\cap\{w=0\})=\binom33+1=2$. Its contribution
$12\cdot2=24$ already exceeds $\mu+d-1=18$.

The same example gives equality in \eqref{eq:main} without right
equivalence to a homogeneous polynomial. Such an equivalence, after
absorbing its linear part, would give $f=f_3\circ\varphi$ with
$d\varphi_o=\mathrm{id}$. Comparing quartic terms forces
$xyw^2\in J(f_3)$, yet its class is the nonzero tensor
$xy\otimes w^2$ in
\[
 S/J(f_3)\simeq\mathbb C[x,y]/(x^2,y^2)\otimes_{\mathbb C}
 \mathbb C[z,w]/(zw,z^2+3w^2).
\]
\end{example}

\subsection{Logarithmic forms and the negative twist}

For $l\ge0$ all the coefficients in \eqref{eq:flags} are nonnegative.
At $l=-1$ the same formula gives the alternating sum
\[
 Q_{a,n}(-1)=\sum_{i=0}^{n-2}(-1)^i T_{n-i}(a).
\]
To obtain a lower bound, we compare $Q_{a,n}(-1)$ with
$h^0(F_{a,n}(-A))$. The following alternating sum controls
the contribution from higher cohomology.
With $m=n-1$ and $0<s<1$, put
\[
 L(s)=\sum_{q=1}^m\sum_{i\ge1}(-1)^{i+1}
 h^{q+i}\bigl(Y,\Omega_Y^{m-q}(\log D)(\lfloor sD'\rfloor)\bigr).
\]

\begin{lemma}\label{lem:yau-high-cohomology}
Let $n\ge4$ and $0<a<1$, and suppose that $ae\notin\mathbb Z$ for
every multiplicity $e$ of $D'$. Then
\begin{equation}\label{eq:signed-tail}
 \chi(F_{a,n}(-A))+L(1-a)
 \ \ge\ h^0(F_{a,n}(-A))
 \ \ge\ T_n(a)-T_{n-1}(a).
\end{equation}
If $n=4$, then $L(1-a)\ge0$.
\end{lemma}

\begin{proof}
We first bound $L(1-a)$ from below by an alternating sum for
top forms. We then identify that sum with
$h^0(F_{a,n}(-A))-\chi(F_{a,n}(-A))$.

Put $s=1-a$, $\mathcal A^r=\Omega_Y^r(\log D)$ and
$B_s^r=\mathcal A^r(\lfloor sD'\rfloor)/\mathcal A^r$.
With $r=m-q$ and $b=q+i$, the sum defining $L(s)$ runs over
$r<m$ and $r+b>m$. In this range both $H^b(\mathcal A^r)$ and
$H^{b+1}(\mathcal A^r)$ vanish by Lemma~\ref{lem:link}. The defining
sequence for $B_s^r$ therefore gives
\[
 H^b\bigl(Y,\mathcal A^r(\lfloor sD'\rfloor)\bigr)
       \simeq H^b(Y,B_s^r).
\]
The exterior derivative makes $B_s^\bullet$ a complex of sheaves
of $\mathbb C$-vector spaces. Starting at zero, increase
the pole divisor to $\lfloor sD'\rfloor$ one component at a time.
Each new coefficient is a positive integer, hence invertible in
characteristic zero. Lemma~\ref{lem:pole} gives an exact complex at
each successive quotient, so the entire quotient $B_s^\bullet$ is exact.

Let $B_s^{<m}$ be the complex obtained by deleting the final term
$B_s^m$ and keeping $B_s^{m-1}$ unchanged. Exactness of $B_s^\bullet$
gives a quasi-isomorphism $B_s^{<m}\simeq B_s^m[1-m]$ induced by
the last differential.
All terms have proper support, so we obtain a spectral sequence
of finite-dimensional spaces
\[
 E_1^{r,b}=H^b(Y,B_s^r)\quad(0\le r<m)
 \quad\Longrightarrow\quad H^{r+b-m+1}(Y,B_s^m).
\]

On page $u$ put
\[
 E_u^k=\bigoplus_{r+b=k}E_u^{r,b},\qquad
 S_u=\sum_{k>m}(-1)^{k-m-1}\dim E_u^k.
\]
Then $S_1=L(s)$ by
$r=m-q$, $b=q+i$. Let $\rho_u^k$ be the rank of the differential
from total degree $k$ to $k+1$. Since
\[
 \dim E_{u+1}^k=\dim E_u^k-\rho_u^{k-1}-\rho_u^k,
\]
each rank with both endpoints above $m$ occurs twice with opposite
signs. The first retained degree is $m+1$ and has positive sign. Hence
\[
 S_u-S_{u+1}=\operatorname{rank}(d_u\colon E_u^m\to E_u^{m+1})\ge0 .
\]

At the limit, $H^b(Y,B_s^m)$ occurs in total degree $k=m-1+b$.
Thus $k>m$ means $b\ge2$ and $(-1)^{k-m-1}=(-1)^b$. Summing the
inequalities over the pages gives
\begin{equation}\label{eq:top-column}
 L(s)\ge S_\infty=\sum_{b\ge2}(-1)^b h^b(Y,B_s^m).
\end{equation}
For $n=4$ we have $m=3$ and $\dim\operatorname{Supp}B_s^3\le2$.
Only the term of degree two can survive, giving $L(s)\ge h^2(Y,B_s^3)\ge0$.

To compare \eqref{eq:top-column} with $Q_{a,n}(-1)$, note that
$ae\notin\mathbb Z$ gives $1+\lfloor(1-a)e\rfloor=e-\lfloor ae\rfloor$
for each multiplicity $e$. Thus
$W:=D+\lfloor sD'\rfloor=D'-\lfloor aD'\rfloor$. Write
\[
 \begin{array}{lll}
 \mathcal U=\omega_Y(D), & \mathcal W=\omega_Y(W), & B_s^m=\mathcal W/\mathcal U,\\
 M=M_{a,n}(-A), & K=\omega_H(-A), & F=F_{a,n}(-A).
 \end{array}
\]
Consider the exact sequences
\[
 0\to\mathcal U\to\mathcal W\to B_s^m\to0,\qquad
 0\to M\to K\to F\to0.
\]

Since $D'=-\nu^*A$, the projection formula and Lemma~\ref{lem:kv} give
$R\nu_*\mathcal W\simeq M$. For $K$ use the residue sequence twisted
by $-A$. Over $U$, trivializing the factors pulled back from $Z$, it reads
\[
 0\longrightarrow\mathcal O_B(-nA)\longrightarrow
 \mathcal O_B((d-n)A)\longrightarrow K\longrightarrow0 .
\]
The middle term is acyclic in positive degrees since $d-n\ge1-n$.
The first term has just one positive cohomology group, of dimension
one in degree $n-1$, by Lemma~\ref{lem:ambient}. Thus, using
Lemma~\ref{lem:link} for $\mathcal U$, we get
\[
 h^b(Y,\mathcal U)=h^b(H,K)=\mathbf1_{\{b=m-1\}}\qquad(b>0).
\]

To prove injectivity of $H^b(Y,\mathcal U)\to H^b(Y,\mathcal W)$
for $b>0$, it remains to treat $b=m-1$. Quotient both sheaves
by $\omega_Y$. As $H^i(Y,\omega_Y)=0$ for $i>0$, adjunction
identifies the map in this degree with
\[
 H^{m-1}(D,\omega_D)\longrightarrow H^{m-1}(W,\omega_W).
\]
Both $D$ and $W$ are proper effective Cartier divisors on the smooth
$Y$, hence Gorenstein, including when $W$ is nonreduced. The map
$\omega_D\to\omega_W$ is the trace for $D\hookrightarrow W$.
Indeed, dualizing the restriction $\mathcal O_W\to\mathcal O_D$
using $0\to\mathcal O_Y(-T)\to\mathcal O_Y\to\mathcal O_T\to0$
for $T=D,W$ gives the inclusion of the two quotients of meromorphic
forms.
Under Serre duality this trace corresponds to restriction
$H^0(W,\mathcal O_W)\to H^0(D,\mathcal O_D)$.
It is surjective since constants span the target by Lemma~\ref{lem:link}.

For $b>0$, injectivity in degrees $b$ and $b+1$ identifies
$H^b(B_s^m)$ with $H^b(\mathcal W)/H^b(\mathcal U)$. Hence
\[
 h^b(B_s^m)=h^b(\mathcal W)-h^b(\mathcal U)=h^b(M)-h^b(K)\quad(b>0).
\]

Since $m\ge3$, $H^1(K)=0$. The second sequence therefore gives
\[
 0\to H^1(F)\to H^2(M)\to H^2(K)\to H^2(F)\to\cdots .
\]
Taking alternating dimensions and using \eqref{eq:top-column} gives
\begin{align*}
 h^0(F)-\chi(F)
 &=\sum_{b\ge2}(-1)^b\bigl(h^b(M)-h^b(K)\bigr)\\
 &=\sum_{b\ge2}(-1)^b h^b(B_s^m)\le L(s).
\end{align*}

Finally, taking sections in \eqref{eq:restrict} for $j=n$ and $l=-1$
identifies $H^0(F)$ with the kernel of
$H^0(F_{a,n})\to H^0(F_{a,n-1}(-A))$.
Since $n\ge4$, a further hyperplane in the flag gives an injection
$F_{a,n-1}(-A)\hookrightarrow F_{a,n-1}$. Hence
\[
 h^0(F)\ge T_n(a)-h^0(F_{a,n-1}(-A))
         \ge T_n(a)-T_{n-1}(a).
\]
\end{proof}

\section{A uniform bound along the exceptional divisor}\label{sec:transfer}

In characteristic $p$ there are two ways to obtain poles of order
at most $p$ along the smooth part of $X$. We can differentiate
simple poles up to order $p-1$, or pull them back by Frobenius.
We first extend the differential operator construction to the
resolution. The aim is to bound the extra cohomology along $E$ by
$O(p^{n-1})$, so that it disappears after division by $p^n$.

\subsection{The arithmetic model}\label{subsec:transfer-model}

By Lemma~\ref{lem:projective-representative} we may work
with a projective hypersurface whose equation $f$ on $U$ is a
polynomial. We will write the entire diagram over
one finitely generated $\mathbb Z$-subalgebra $\Lambda\subset\mathbb C$.

Put $S_0=\operatorname{Spec}\Lambda$. A \emph{model} of a complex
variety $T$ over $\Lambda$ consists of a scheme $T_\Lambda$ of
finite presentation over $S_0$ and an identification of its base
change to $\mathbb C$ with $T$. For the inclusion
$\Lambda\hookrightarrow\mathbb C$ and a homomorphism
$s\colon\Lambda\to k$ to an algebraically closed field of
characteristic $p$, the two base changes are
\[
 T_\Lambda\times_{S_0}\operatorname{Spec}\mathbb C\simeq T,
 \qquad T_s=T_\Lambda\times_{S_0}\operatorname{Spec}k .
\]
The identifications respect the maps, divisors and flag.
Applying $s$ to all coefficients gives the diagram on the
geometric fiber over $s$.

Fix a flag as in Lemmas~\ref{lem:general-sections} and~\ref{lem:yau-sectional-defects}.
We call $p$ \emph{good} for a model if $S_0$ has a geometric point
$s\colon\Lambda\to k$ of characteristic $p$.
Concretely, if $\Lambda=\mathbb Z[b_1,\ldots,b_N]$, we choose the
values $s(b_i)$ in $k$ subject to all the relations among the $b_i$.
Localizing at $a$ requires $s(a)\ne0$. The choice of $p$ alone
need not determine these values. We use the same notation on the
model and its geometric fibers. Differentials and vector fields
are relative to the base.

For specialization take the sheaves of Section~\ref{sec:sections} with $-1\le l\le n-2$,
including the logarithmic forms defining $L(v)$ for $0<v<1$,
and add
\[
 \Omega_Y^r(\log D)(-hD')\quad(0\le r,h\le n-1),\qquad
 \omega_Y(-\lfloor tD'\rfloor)\quad(0\le t\le n-1).
\]

\begin{lemma}[Specialization of the geometric data]\label{lem:geometric-specialization}
The diagram with its flag admits a common model over a smooth
finitely generated $\mathbb Z$-subalgebra $\Lambda\subset\mathbb C$.
All sufficiently large primes are good. On every geometric fiber
in positive characteristic the sections retain multiplicity $d$,
the chosen resolutions have simple normal crossings boundary with
the same multiplicities, and the resolved pair and its Frobenius
twist lift to $W_2(k)$. For the sheaves above, formation of the
relevant higher direct images commutes with passage to each
geometric fiber. The quantities $T_j(a),J_j(a)$, $Q_{a,j}(l)$ and
$L(v)$ retain their characteristic-zero values
in the indicated ranges.
\end{lemma}
\begin{proof}
We construct the model directly from the equations of the diagram.

\emph{The hypersurface, flag and blowup.}
Choose a basis whose first $j$ vectors span $L_j$. Then
$o=[1:0:\cdots:0]$ and $L_j=(x_{j+1}=\cdots=x_n=0)$ on $U$.
In these coordinates $X$ has equation
\[
 F(X_0,\ldots,X_n)=\sum_{\ell=d}^r X_0^{r-\ell}
 f_\ell(X_1,\ldots,X_n),\qquad f=F(1,x_1,\ldots,x_n).
\]
Let $a_1,\ldots,a_M$ be the coefficients of $F$ in these coordinates
and $c$ a nonzero coefficient of $f_d|_{L_2}$. Start with
\[
 \Lambda_0=\mathbb Z[a_1,\ldots,a_M,c^{-1}]\subset\mathbb C,
 \qquad X_{\Lambda_0}=V(F)\subset\mathbb P^n_{\Lambda_0}.
\]
The point $[1:0:\cdots:0]$ gives a section
$o_{\Lambda_0}\colon\operatorname{Spec}\Lambda_0\to X_{\Lambda_0}$,
and the same linear equations define the flag. Since $c$ is a unit,
$f_d|_{L_2}$ stays nonzero, so each $f|_{L_j}$ has order $d$
on every fiber.

Blow up the section $o_{\Lambda_0}$ in $\mathbb P^n_{\Lambda_0}$.
Over $U_{\Lambda_0}$ the blowup is given by $x_i y_k=x_k y_i$,
where $[y_1:\cdots:y_n]$ are coordinates on the space of directions.
In the chart $y_i=1$, put $t=x_i$, so $x_k=ty_k$. Removing the
factor $t^d$ from $f(ty)$ gives
\[
 E=(t=0),\qquad H=\left(\sum_{\ell=d}^r t^{\ell-d}f_\ell(y)=0\right).
\]
At $t=0$ the equation of $H$ restricts to the nonzero polynomial
$f_d(y)$ on every fiber. Hence it gives the strict transform
fiber by fiber, also after restriction to each $L_j$.

\emph{The resolution.}
Since $\nu$ is projective, embed $Y$ as a closed subscheme of
$H\times\mathbb P^N$ so that the first projection induces $\nu$.
Include
equations for the $D_\lambda$, formulas for the inverse of $\nu$
off $E$, and the local identities
\[
 \nu^*t=u\prod_\lambda z_\lambda^{e_\lambda},
\]
where $t$ defines $E$, the $z_\lambda$ define the components of $D$
through the point, and $u$ is a unit. On a finite affine cover,
clearing denominators expresses the gluing and inverse relations
as polynomial identities modulo the defining ideals. Only finitely
many coefficients occur in the equations and the identities.
Adjoining these to $\Lambda_0$ gives $\Lambda$, with
$Y_\Lambda\setminus D_\Lambda\simeq H_\Lambda\setminus E_\Lambda$.
The inverse images of $\mathbb P(L_j)$ under $q|_H$ and $\rho$
give the models of $H_j$ and $Y_j$.

We may now shrink $S_0$, that is, replace $\Lambda$ by $\Lambda[1/a]$
for $a\ne0$. The smoothness of $X_j$ off the marked section and the
smoothness of all intersections $Y_j\cap\bigcap_{\lambda\in I}D_\lambda$
in the expected dimensions hold on the generic fiber, as one sees
after extension to $\mathbb C$. By Chevalley's theorem the images of the
failure loci are constructible and miss the generic point. Removing
their closures gives relative simple normal crossings at each level
of the flag. The local equations above preserve the multiplicities
of $D'$.

\emph{Good primes and the lift.}
Since $\operatorname{Frac}\Lambda$ is separably generated over
$\mathbb Q$, we may shrink $S_0$ further so that it is smooth over
$\operatorname{Spec}\mathbb Z$. The image of each nonempty open
of $S_0$ is then open and contains the generic point of
$\operatorname{Spec}\mathbb Z$. Thus all but finitely many primes
remain good after each shrinking.

Smoothness of $S_0$ also supplies the lift needed in
Lemma~\ref{lem:di}(ii). For a geometric point $s$ as above, the
map $\Lambda\to k$ lifts through $W_2(k)\twoheadrightarrow k$,
whose kernel has square zero. Pulling back the relative pair
$(Y_\Lambda,D_\Lambda)$ along this lift gives a lift of
$(Y_s,D_s)$ over $W_2(k)$. Base change by the Witt Frobenius
then lifts $(Y_s^{(1)},D_s^{(1)})$.

\emph{Cohomology on the fibers.}
The list of sheaves is finite since each coefficient
$\lfloor te_\lambda\rfloor$ takes only finitely many values.
After a single localization, generic freeness and the \v Cech
argument in the proof of Lemma~\ref{lem:yau-sectional-defects}
preserve the direct image identities and exact sequences on every
geometric fiber.

Over $U$ the higher direct images under $g$ are supported on a
thickening of the marked section, finite over $S_0$. Their modules
of sections become finite free, so the dimensions entering $L(v)$
agree with those in characteristic zero. Proper support of $F_{a,j}$
and $G_{a,j}$ gives the same conclusion for $T_j(a),J_j(a)$ and
$Q_{a,j}(l)$ in the indicated range.
\end{proof}

The order $p-1$ of the operators varies with the characteristic.
If we localized separately at each order $j$, the excluded
primes could include $p$ precisely when $j=p-1$. We therefore
treat all orders on the same model.

\subsection{Simple poles and tangential derivatives}\label{subsec:smooth-poles}

Off $E$ we start with simple poles. On a fiber of characteristic
$p$, we want to present $\omega_Z((j+1)X)/\omega_Z$ by
operators of order at most $j$ for $0\le j<p$.
In \'etale coordinates
$(f,y_1,\ldots,y_m)$, $m=n-1$, write
$\eta=dy_1\wedge\cdots\wedge dy_m$ and $\beta=(df/f)\wedge\eta$.
Residue identifies $\omega_Z(X)/\omega_Z$ with $\omega_X$ and
sends $[\beta]$ to $\eta$. We use the right action on top forms,
$\beta\cdot\delta=-\mathcal L_\delta\beta$. Normal differentiation
raises the pole order. Tangential differentiation can be transferred
to the coefficient of the residue.

For a local function $c$ on $X$, represent $(c\beta)\cdot P$ by
the formal tensor $c\eta\otimes P$.
Already in order one we must impose the relation
\[
 (\partial_{y_i}c)\eta\otimes1+c\eta\otimes\partial_{y_i}=0 .
\]
The Spencer differential imposes these relations and their
composites with higher order operators. Lower form degrees record
the relations among them.

\subsection{Logarithmic transfer and the boundary estimate}

Near $E=(t=0)$ use the vector fields preserving its ideal. In
coordinates $(t,y_1,\ldots,y_{n-1})$ a local frame of
$\mathcal T_B(-\log E)$ is given by
$t\partial_t,\partial_{y_1},\ldots,\partial_{y_{n-1}}$.
Its dual frame consists of $dt/t$ and the $dy_i$.
Since $\nu^*t$ is a unit times a monomial in local
equations of $D$, pullback gives
$\nu^*\Omega_B^1(\log E)\to\Omega_Y^1(\log D)$.

Write $\mathcal P_{\le j}$ for the part of order at most $j$ in
the enveloping algebra of $\mathcal T_B(-\log E)$. Thus
$\mathcal P_{\le0}=\mathcal O_B$ and $\mathcal P_{\le j}=0$ for $j<0$.
We use logarithmic transfer for
right modules (cf.~\cite[\S3]{WZ} in characteristic zero).
For $\nu\colon Y\to H\hookrightarrow B$ we define a complex on
$Y$ and its derived direct image on $B$ by
\[
 \mathcal K_j^{-q}=\Omega_Y^{m-q}(\log D)
       \otimes_{\mathcal O_Y}\nu^*\mathcal P_{\le j-q}
 \quad(0\le q\le m),\qquad C_j=R\nu_*\mathcal K_j^\bullet
 \quad(j\ge0).
\]

In dual logarithmic coordinate frames $\theta_i,\delta_i$ on $B$,
the differential $\mathcal K_j^{-q}\to\mathcal K_j^{1-q}$ is
\[
 \nabla(\alpha\otimes P)=d\alpha\otimes P+
     \sum_i\nu^*\theta_i\wedge\alpha\otimes\delta_iP ,
\]
where $\delta_iP$ denotes composition. Both terms raise the form
degree by one and the second can raise the operator order by one.
This explains the bound $j-q$ in degree $-q$. In the pullback
$\nu^*\mathcal P_{\le j-q}$ we use left multiplication by functions.
The right action on operators gives the module structure used for
$R\nu_*$.

\begin{lemma}[The transfer differential]\label{lem:transfer-differential}
The formula for $\nabla$ defines a complex of right
$\nu^{-1}\mathcal O_B$-modules independent of the chosen frames.
\end{lemma}
\begin{proof}
The relation $[\delta_i,h]=\delta_i(h)$ supplies the term
$d(\nu^*h)\wedge\alpha\otimes P$ when we compute $\nabla$ using
$\alpha\otimes hP$ in place of $(\nu^*h)\alpha\otimes P$.
The tensor $\sum_i\theta_i\otimes\delta_i$ is the identity, so
the formula is independent of the frame. In coordinate frames
the $\theta_i$ are closed and the $\delta_i$ commute, giving
$\nabla^2=0$.
Right linearity follows from $\delta_i(Ph)=(\delta_iP)h$.
\end{proof}

On a geometric fiber of characteristic $p$ set
\[
 \mathcal L_p=\omega_B(E)^{-1}\otimes\mathcal O_B(-pA),
 \qquad C=C_{p-1}\otimes_{\mathcal O_B}\mathcal L_p .
\]
We use the right action of Lemma~\ref{lem:transfer-differential} in this tensor product. Off $E$ the
factor $\omega_B(E)^{-1}$ converts top forms to functions.
The other factor is $F_B^*\mathcal O_{B^{(1)}}(-A)$, so the
twist by $-A$ on simple poles becomes $-pA$ after pullback.
The pole classes occur in degree zero. In that degree we estimate
only the sections of $\mathcal H^0 C$ locally killed by a power of
the ideal of $E$. They form the subsheaf
$\mathcal H^0_E(\mathcal H^0 C)$.

\ifdim\dimexpr\pagegoal-\pagetotal\relax<18\baselineskip\newpage\fi
\begin{proposition}[Uniform boundary estimate]\label{prop:boundary}
After localizing $\Lambda$, on every geometric fiber of sufficiently
large characteristic $p$, we have
\[
 \begin{aligned}
 h^a(B,\mathcal H^i C)&=O(p^{n-1}) &&(i\ne0),\\
 h^a(B,\mathcal H^0_E(\mathcal H^0 C))&=O(p^{n-1})
 \end{aligned}
 \qquad(a\ge0),
\]
with constants independent of the fiber. The sheaves in both
estimates are supported on a fixed thickening of $E$, so the
same bounds hold on $B_U$.
\end{proposition}

\noindent\emph{Plan of the proof of Proposition~\ref{prop:boundary}.}
Since the order $p-1$ varies with the characteristic, we consider
the cohomology sheaves of all $C_j$ together. In
Section~\ref{subsec:rees} we bound the dimension of their symbol
support over $E$ by $n-1$. In Section~\ref{subsec:specialization}
we show that $E$-torsion commutes with specialization and bound
its cohomology in large orders by that of twists of a fixed sheaf.
At the end of Section~\ref{subsec:boundary-growth} we take $j=p-1$
and deduce both estimates from the dimension bound.

\subsection{The Rees module and its symbol support}\label{subsec:rees}

To handle the inclusions $\mathcal P_{\le j}\subseteq
\mathcal P_{\le j+1}$ simultaneously, form the Rees algebra
$\mathcal R=\bigoplus_{j\ge0}\mathcal P_{\le j}z^j$ with $z$
central. Multiplication by $z$ realizes these inclusions.
Write $\mathcal S=\operatorname{Sym}_{\mathcal O_B}\mathcal T_B(-\log E)$
for the algebra of symbols.

\begin{lemma}[Coherence in all orders]\label{lem:rees-coherence}
For each $i$, the graded right $\mathcal R$-module
$M^i=\bigoplus_{j\ge0}\mathcal H^i(C_j)$ is coherent.
\end{lemma}
\begin{proof}
By the Poincar\'e--Birkhoff--Witt theorem
\cite[Theorem~3.1]{Rinehart}, ordered monomials in the $\delta_i$
give left bases on the model and its fibers, so
$\mathcal R/(z)\simeq\mathcal S$.
Give functions and $z$ weight zero and the $z\delta_i$ weight one.
Commutators lower weight, so PBW identifies the associated graded
algebra with $\mathcal S[z]$. Lifting generators of initial ideals
shows that $\mathcal R$ is locally left and right noetherian.
Assemble the $\mathcal K_j^\bullet$ into a graded complex
$\mathcal K$ by replacing $\mathcal P_{\le j-q}$ by
$\mathcal R(-q)$ and $d,\delta_i$ by $z\,d,z\delta_i$. Since $\mathcal R(-q)_j=\mathcal R_{j-q}$,
the differential has Rees degree zero. Taking higher direct images
termwise and applying the projection formula in each degree gives
\[
 E_1^{-q,b}=R^b\nu_*\Omega_Y^{m-q}(\log D)\otimes_{\mathcal O_B}
 \mathcal R(-q)\ \Longrightarrow\
 M^{b-q}=\mathcal H^{b-q}(R\nu_*\mathcal K).
\]
Right multiplication is linear for the left action of functions,
so this is a spectral sequence
of graded right modules. The direct images of the forms are coherent
by properness, and their local generators tensored with $1$ generate
the first page over $\mathcal R$. Each degree is also coherent on
the right over $\mathcal O_B$ by the finite order filtration, since
the two actions of functions agree on symbols. Boundedness and
noetherianity give the assertion.
\end{proof}

Modulo $z$, the module $M^i$ becomes a module over the commutative
algebra $\mathcal S$. Its support on the logarithmic cotangent bundle
$V=\operatorname{Spec}_B\mathcal S$ is the \emph{symbol support} of $M^i$.

\begin{lemma}[Symbol support over the exceptional divisor]\label{lem:boundary-symbols}
For $i\ne0$, $M^i$ vanishes off $E$. For every $i$, after localization,
\[
 \dim\bigl(\operatorname{Supp}_V(M^i/M^iz)\cap V|_E\bigr)_s
 \le n-1
\]
on every geometric fiber $s$ of $S_0$.
\end{lemma}
\begin{proof}
The order inclusions split locally on the left, so $z$ acts
injectively on the terms of $\mathcal K$. The cohomology sequence gives
\[
 M^i/M^iz\hookrightarrow
 \mathcal H^i(R\nu_*(\mathcal K/z\mathcal K)).
\]
Reducing modulo $z$ removes the exterior derivative $z\,d$.
The class of $z\delta_i$ is the symbol of $\delta_i$, since the
degree-$j$ quotient is $\mathcal P_{\le j}/\mathcal P_{\le j-1}$.
On $Y\times_B V$ the resulting differential
is exterior multiplication by the pullback of the tautological
covector to $\Omega_Y^1(\log D)$. Since the bundle projections are
affine, the right hand side is the $i$th cohomology sheaf of the derived
pushforward of this complex to $V$. The complex is exact wherever
the pulled-back covector is nonzero. Thus its pushforward has
cohomology supported on the image $\Xi$ of the zero locus under
the proper projection $Y\times_B V\to V$.

Off $E$ we have a smooth hypersurface embedding.
The $m$ tangential
symbols form a regular sequence, so the Koszul complex has cohomology
only in degree zero. Pushforward along the embedding is exact.
For $i\ne0$ this gives $M^i=M^iz$ off $E$, hence $M^i=0$ there
by induction on degree.

To bound $\Xi$ over $E$, refine the strata of $D$ on the generic
fiber into smooth pieces $S'$ mapping smoothly to smooth locally
closed $S\subset E$. This follows by generic smoothness in
characteristic zero and noetherian induction. Spread out these
finitely many pieces and maps, inverting the multiplicities of $D'$.

At $y\in S'$ over $b\in S$, write $\nu^*t=u\prod_i y_i^{b_i}$
for a local equation $t$ of $E$, with $u$ a unit. Since
\[
 \nu^*(d\log t)=d\log u+\sum_i b_i\,d\log y_i ,
\]
a covector at $b$ pulling back to zero at $y$ has residue $\lambda$
with $b_i\lambda=0$ for every branch. Thus $\lambda=0$, so the
covector lies in the cotangent space of $E$. Its ordinary pullback vanishes
on $T_yS'$ since the kernel of the map from ordinary to logarithmic
cotangent spaces at $y$ is spanned by the $dy_i$. As
$T_yS'\to T_bS$ is surjective, the covector lies in the conormal
bundle of $S$ in $E$. Each such bundle has dimension
$\dim S+\operatorname{codim}_E S=n-1$ on the fiber.
\end{proof}

\subsection{Specialization and the boundary filtration}\label{subsec:specialization}

Let $T^i=\mathcal H^0_E(M^i)$ be the $E$-torsion in $M^i$.
By Lemma~\ref{lem:boundary-symbols}, $T^i=M^i$ for $i\ne0$. To obtain a fixed
thickening of $E$ in Proposition~\ref{prop:boundary}, we need one
power of its ideal that kills all $T^i$ in every order and on
every fiber.

\begin{lemma}[Uniform specialization]\label{lem:boundary-specialization}
The $T^i$ are coherent graded right modules killed by a common
power of the ideal of $E$. After localization, for every geometric
fiber with field $k$,
\[
 M^i_k:=M^i\otimes_\Lambda k\simeq
 \bigoplus_{j\ge0}\mathcal H^i(C_{j,k}),\qquad
 T^i_k:=T^i\otimes_\Lambda k\simeq\mathcal H^0_{E_k}(M^i_k).
\]
The first isomorphism respects the graded right $\mathcal R_k$-action.
In particular, $M^0_k$ is locally generated in degrees bounded
independently of the fiber.
\end{lemma}
\begin{proof}
In coordinates with $E=(t=0)$ we have
$(zt\partial_t)t=t(zt\partial_t+z)$, and the other coordinate
generators commute with $t$. Thus $\mathcal Rt^r=t^r\mathcal R$.
The kernels of right multiplication by $t^r$ on $M^0$ are
submodules. The chain stabilizes at $T^0$ by
Lemma~\ref{lem:rees-coherence}. For $i\ne0$ choose finitely many
local generators of $M^i$. By Lemma~\ref{lem:boundary-symbols}
each vanishes after inverting $t$, hence is killed by a power of $t$.
The commutation relation extends the bound to all right multiples.
A finite cover and the bounded range of $i$ give a common power.

To prove base change for all orders, we first show that any finite
list of coherent graded right $\mathcal R$-modules
becomes $\Lambda$-flat after localization. Indeed, assign weight
zero to finite sets of local homogeneous generators. The associated
graded modules for the weight filtration of
Lemma~\ref{lem:rees-coherence} are finite over $\mathcal S[z]$.
Generic freeness makes them flat. Flatness passes to the weight
pieces, their successive extensions and their filtered union.

Apply this flatness assertion to the $M^i$. Over an affine open of $B$, compute
$R\nu_*\mathcal K$ by a finite affine \v Cech cover of its inverse
image. In every degree the total complex has flat terms by relative
smoothness and PBW, and flat cohomology by the preceding paragraph.
Thus tensoring with $k$ commutes with cohomology as in
the proof of Lemma~\ref{lem:yau-sectional-defects}. The right action commutes with both
differentials and $\mathcal R\otimes_\Lambda k=\mathcal R_k$ by PBW.
This proves the first isomorphism. A fixed finite set of local
homogeneous generators of $M^0$ therefore generates on every fiber.

For $i\ne0$ the second isomorphism follows from the common
annihilator. In degree zero we must rule out new torsion on a
fiber. Put $\overline M=M^0/T^0$. Right
multiplication by $t$ is injective on $\overline M$ and its image
is a right submodule. Make $\overline M$ and $\overline M/\overline M t$
flat by the same weight argument. Then both sequences of
$\Lambda$-modules
\[
 0\to T^0\to M^0\to\overline M\to0,\qquad
 0\to\overline M\xrightarrow{\cdot t}\overline M
   \to\overline M/\overline M t\to0
\]
remain exact on fibers. Hence $T^0_k$ is precisely the $t$-power
torsion of $M^0_k$.
\end{proof}

To estimate one order at a time we introduce a variable $w$
for the filtration by powers of $z$.
Let $\pi\colon P=\operatorname{Proj}_B\mathcal S[w]\to B$, with
$w$ and the linear symbols of degree one.

\begin{lemma}[Projective bound for the order pieces]\label{lem:boundary-proj}
For each $i$ there is a coherent sheaf $\mathcal F_i$ on $P$
with fiberwise support of dimension at most $n-1$ such that,
after localization,
\[
 h^a(B_k,(T^i_k)_j\otimes L)
 \le h^a(P_k,\mathcal F_{i,k}(j)\otimes\pi_k^*L)
\]
for every geometric fiber, every line bundle $L$ on $B_k$,
$a\ge0$ and $j\ge j_0$, with $j_0$ independent of the fiber.
\end{lemma}
\begin{proof}
Fix $i$ and write $T=T^i$, $M=M^i$. Filter $T$ by
$F^rT=T\cap Mz^r$, so $(F^{j+1}T)_j=0$. Then
\[
 \mathcal G=\bigoplus_{r\ge0}F^rT/F^{r+1}T
 \hookrightarrow\bigoplus_{r\ge0}Mz^r/Mz^{r+1}
 \twoheadleftarrow (M/Mz)[w].
\]

Here $\operatorname{gr}_{(z)}\mathcal R=\mathcal S[w]$ since
$z$ is central and regular. The surjection sends $\bar v w^r$
to the class of $vz^r$. In the order and filtration gradings,
$w$ has bidegree $(1,1)$ and a linear symbol has bidegree $(1,0)$.
Thus $\mathcal G$ is finite over $\mathcal S[w]$. Its support
projects into $\operatorname{Supp}_V(M/Mz)\cap V|_E$, since the
power of the ideal of $E$ killing $T$ also kills $\mathcal G$.
The image has fiberwise dimension at most $n-1$ by
Lemma~\ref{lem:boundary-symbols}, and $w$ adds at most one dimension.
Projectivizing in the order grading
therefore gives $\mathcal F_i=\widetilde{\mathcal G}$ with fiberwise
support of dimension at most $n-1$.

By generic freeness make $\mathcal G$ flat over $\Lambda$. Each
bihomogeneous piece is then flat. In degree $j$ the finite filtration
specializes to a filtration of $(T_k)_j$ with graded sum
$\mathcal G_j\otimes_\Lambda k$, where $\mathcal G_j=\bigoplus_r\mathcal G_{j,r}$.

For $j\ge j_0$, the Proj correspondence and Serre vanishing give
\[
 \mathcal G_j\simeq\pi_*\mathcal F_i(j),\qquad
 R^b\pi_*\mathcal F_i(j)=0\quad(b>0).
\]
The same $j_0$ works on every fiber. On a finite affine cover
of $B$ the standard \v Cech complexes augmented by $\mathcal G_j$
are bounded exact complexes of flat $\Lambda$-modules, since their
terms are graded pieces of $\mathcal G$ and its homogeneous
localizations. They remain exact after tensoring with $k$.
Subadditivity along the filtration now bounds the left hand side
by $h^a(B_k,(\mathcal G_j\otimes_\Lambda k)\otimes L)$, which equals
the right hand side by Leray and the projection formula.
\end{proof}

\subsection{Cohomology growth and proof of the estimate}\label{subsec:boundary-growth}

When $j=p-1$, the two varying twists in the projective bound
combine into the $p$th power of a single line bundle, up to a
fixed factor. We need a growth estimate that allows this line
bundle to be arbitrary.

\begin{lemma}[Growth under powers of a line bundle]\label{lem:power-growth}
Let $\mathcal F$ be a coherent sheaf on a projective $\Lambda$-scheme
and $L$ a line bundle. If the support of $\mathcal F$ has dimension
at most $e$ on every geometric fiber, then after localization
\[
 h^a(\mathcal F_k\otimes L_k^r)=O((r+1)^e)
 \qquad(r,a\ge0)
\]
uniformly over the geometric fibers.
\end{lemma}
\begin{proof}
Write $L=H_1\otimes H_0^{-1}$ with both $H_i$ very ample.
Over the infinite fraction field choose sections of $H_i$ avoiding
the associated points of $\mathcal F$. Spreading out and using
generic flatness and semicontinuity, we obtain sequences
\[
 0\to\mathcal F\to\mathcal F\otimes H_i\to\mathcal Q_i\to0
 \qquad(i=0,1)
\]
exact on every fiber, with the $\mathcal Q_i$ supported in fiber
dimension at most $e-1$. The untwisted cohomology is uniformly
bounded after localization.

On a fiber write $\mathcal F_r=\mathcal F\otimes L^r$.
Compare $\mathcal F_r$ and $\mathcal F_{r+1}$ through the common
middle term $\mathcal F_r\otimes H_1=\mathcal F_{r+1}\otimes H_0$.
The absolute change in $h^a$ is bounded by the sum of $h^{a-1}$
and $h^a$ of $\mathcal Q_1\otimes L^r$ and
$\mathcal Q_0\otimes L^{r+1}$, with $h^{-1}=0$.
For $e=0$ both quotients vanish. Otherwise induction on $e$
bounds the change by $O((r+1)^{e-1})$. Summing proves the lemma.
\end{proof}

\begin{proof}[Proof of Proposition~\ref{prop:boundary}]
By Lemma~\ref{lem:boundary-specialization} the sheaves in the
proposition are $(T^i_k)_{p-1}\otimes\mathcal L_p$, supported on a
fixed thickening of $E$. We suppress $k$. For $p-1\ge j_0$,
Lemma~\ref{lem:boundary-proj} gives
\[
 \begin{aligned}
 h^a(B,(T^i)_{p-1}\otimes\mathcal L_p)
 &\le h^a(P,\mathcal F_i(p-1)\otimes\pi^*\mathcal L_p)\\
 &=h^a(P,\mathcal A_i\otimes L^p),
 \end{aligned}
\]
where $\mathcal A_i=\mathcal F_i(-1)\otimes\pi^*(\omega_B(E)^{-1})$
and $L=\mathcal O_P(1)\otimes\pi^*\mathcal O_B(-A)$.
Since $\dim\operatorname{Supp}\mathcal A_i\le n-1$ on each fiber,
Lemma~\ref{lem:power-growth} gives the bound $O(p^{n-1})$.
\end{proof}

\section{The comparison map and its cohomology}\label{sec:gauge}

\subsection{The comparison problem}\label{subsec:pole-coefficients}
Work on a geometric fiber as in Proposition~\ref{prop:boundary},
with $p$ larger than $n$ and all multiplicities of $D'$ on the flag.
Our aim is to extend the identification of $C$ with pole classes
off $E$ and to measure the resulting difference in cohomology.

Let $I\subseteq\mathcal O_B$ be the inverse image of
$M_0\otimes\omega_H^{-1}\subseteq\mathcal O_H$ under restriction
to $H$, where $M_0=\nu_*\omega_Y$. Thus $I$ selects the simple
poles whose residues extend to $Y$. To match the twist $-pA$ in
$C$, put
\[
 \mathcal L=I^{(1)}(H-A)/\mathcal O_{B^{(1)}}(-A),\qquad
 Q=F_B^*\mathcal L=I^{[p]}(p(H-A))/\mathcal O_B(-pA).
\]
Cartier can impose stronger vanishing along $E$ than membership
in $F_{B*}Q$ requires. We seek a subsheaf $Q'$ that records this
vanishing, so that the top forms cancel in the comparison below.
For $\alpha\in\mathcal B_p=\{0,\ldots,p-1\}^n$ put
$s_\alpha=(p-n-|\alpha|)/p$.

\begin{proposition}[Comparison with pole classes]\label{prop:comparison}
There exist a coherent subsheaf $Q'\subseteq F_{B*}Q$ and a morphism
$\Phi\colon F_{B*}C\to Q'$ in $D^b_{\mathrm{coh}}(B^{(1)})$
with the following properties.
\begin{enumerate}
\item[\textup{(i)}] Off $E^{(1)}$, $Q'=F_{B*}Q$ and $\Phi$ is the
Frobenius direct image of the pole isomorphism of order $p-1$.
Thus $\operatorname{Cone}(\Phi)$ is supported on $E^{(1)}$.
Moreover $\mathcal H^0_{E^{(1)}}(Q')=0$.
\item[\textup{(ii)}] For $i>0$, uniformly on the geometric fibers,
\[
 \dim\mathbb H^i(B_U^{(1)},F_{B*}C)-h^i(B_U^{(1)},Q')
 =R_i+O(p^{n-1}),
\]
where
\[
 R_i=\sum_{\alpha:\,s_\alpha>0}\sum_{q=1}^m
 h^{i+q}\!\left(Y_U,\Omega_Y^{m-q}(\log D)(\lfloor s_\alpha D'\rfloor)\right).
\]
\end{enumerate}
\end{proposition}

\noindent\emph{Plan of the proof of Proposition~\ref{prop:comparison}.}
Section~\ref{subsec:local-transfer} identifies $C$ with $Q$ off $E$.
Cartier determines $Q'$ in Section~\ref{subsec:coefficient-maps}.
We glue the two local maps in Section~\ref{subsec:build-phi} to prove
\textup{(i)}. Section~\ref{subsec:positive-cohom} proves \textup{(ii)}
by truncating at order $p-n$ and applying Deligne--Illusie.

\subsection{The pole isomorphism and the local complex}\label{subsec:local-transfer}

\begin{lemma}[The pole isomorphism]\label{lem:pole-transfer}
For $0\le j<p$, the map on $B\setminus E=Z\setminus\{o\}$
\[
 C_j\longrightarrow\omega_Z((j+1)X)/\omega_Z,\qquad
 u\otimes P\longmapsto(\operatorname{Res}_X^{-1}u)\cdot P
\]
is a quasi-isomorphism. For $j<p-1$, multiplication by $z$
corresponds to inclusion of successive pole spaces. In particular
$C\simeq Q$ off $E$.
\end{lemma}
\begin{proof}
The inverse residue gives a simple pole class modulo regular forms.
The action $\omega\cdot\delta=-\mathcal L_\delta\omega$ preserves
regular forms and raises pole order by at most one, so the class
on the right is well defined. Associativity identifies the images
of $(au)\otimes P$ and $u\otimes aP$.

In the coordinates of Section~\ref{subsec:smooth-poles}, lift $c$
locally to $Z$. Modulo regular forms we have
\[
 (c\beta)\cdot\partial_{y_i}=-(\partial_{y_i}c)\beta .
\]
Put
$\tau_i=\iota_{\partial_{y_i}}\eta$. Since
$dy_k\wedge\tau_i=\delta_{ki}\eta$ and $df|_X=0$ in $\Omega_X^1$,
the boundary of $c\tau_i\otimes P$ maps to
\[
 \bigl((\partial_{y_i}c)\beta+(c\beta)\cdot\partial_{y_i}\bigr)
 \cdot P=0 .
\]
Thus the map kills all boundaries in degree zero.

Filter the source in degree $-q$ by operator order plus $q$,
and the target by pole order minus one. Passing to the associated
graded removes the exterior derivative. In filtration degree
$a\le j$ we obtain the degree-$a$ part of the Koszul complex on
the tangential symbols, tensored with $\omega_X$. These symbols
form a regular sequence. Hence only the normal symbol survives,
giving $\omega_X\xi_f^a$ in degree zero. Its generator maps to
\[
 \beta\cdot\partial_f^a
   =a!\,df\wedge\eta/f^{a+1}.
\]
Since $a!$ is a unit, the map is a quasi-isomorphism on each graded
piece and hence on the filtered complexes.
The formula respects inclusions. Off $E$ we have $I=\mathcal O_B$
and $\mathcal L_p=\omega_Z^{-1}$. Thus at $j=p-1$ tensoring the
pole isomorphism with $\mathcal L_p$ gives
$C\simeq\mathcal O_Z(pX)/\mathcal O_Z=Q$.
\end{proof}

We now work over $B_U$, which contains $E$. Fix coordinates
$x_i$ on $U$ centered at $o$ and put $dx=dx_1\wedge\cdots\wedge dx_n$.
In the rational frame $(dx)^{-1}$ we write $u\xi^\gamma$ for the
term with operator $\partial_x^\gamma$ and form coefficient $u$
on the left.

\begin{lemma}[Local form of the transfer complex]\label{lem:transfer-form}
On $B_U^{(1)}$ we have $F_{B*}C\simeq R\nu^{(1)}_*F_{Y*}K$, where
$K$ on $Y_U$ is given by
\begin{equation}\label{coordinate}
 \begin{aligned}
 K^{-q}&=\bigoplus_{|\gamma|\le p-1-q}
 \Omega_Y^{m-q}(\log D)((p-n-|\gamma|)D')\,\xi^\gamma
 \quad(0\le q\le m),\\
 \nabla v&=dv+\sum_i\xi_i\,dx_i\wedge v .
 \end{aligned}
\end{equation}
The logarithmic tangent and canonical bundles satisfy
\[
 \mathcal T_B(-\log E)\simeq b^*\mathcal T_Z\otimes\mathcal O_B(A),
 \qquad \omega_B(E)\simeq b^*\omega_Z\otimes\mathcal O_B(-nA).
\]
\end{lemma}
\begin{proof}
On the chart $t=x_j$, $y_i=x_i/t$ for $i\ne j$, we have
\[
 t\partial_{x_i}=\partial_{y_i}\ (i\ne j),\qquad
 t\partial_{x_j}=t\partial_t-\sum_{i\ne j}y_i\partial_{y_i}.
\]
Under $db$ this logarithmic frame spans
$b^*\mathcal T_Z\otimes\mathcal O_B(A)$. Taking dual determinants
gives the second identity. In an ordered product of these fields,
each derivative hitting $t$ lowers the order and the power of $t$
by one. Thus $t^{|\gamma|}\partial_x^\gamma$ form a left basis by
a triangular change from the PBW basis with ones on the diagonal.
In orders $<p$ we can check these identities on functions off $E$.
Indeed, for an operator acting as zero, testing successively on
$x^\gamma$ recovers the coefficient of $\partial_x^\gamma$ times
the unit $\gamma!$ once lower orders vanish. Local freeness extends
the identities across $E$.

By the projection formula we may twist on the right before applying
$R\nu_*$. A local frame of $\mathcal L_p$ is $t^{n-p}(dx)^{-1}$.
The right action composes each operator with multiplication by
$t^{n-p}$, giving
\[
 (t^r\partial_x^\gamma)\circ t^{n-p}
 =\sum_{h=0}^{\gamma_j}\binom{\gamma_j}{h}(n-p)_h
 t^{n-p+r-h}\partial_x^{\gamma-he_j},\qquad r=|\gamma|,
\]
where $(a)_h$ is the falling factorial and $e_j$ is the $j$th
unit multi-index. Each term of order $r-h$
has a factor $t^{n-p+(r-h)}$. Hence the coefficient sheaf in order $r$ is
$\mathcal O_B((p-n-r)E)$, again by triangularity.

Pullback replaces $E$ by $D'$. Off $D$, left composition by
$\partial_{x_i}$ gives $\nabla$ in \eqref{coordinate} by the product
rule. The $x_i$ generate $\mathcal O_Y(-D')$. Writing $x_i=wb_i$
for a local equation $w$ of $D'$, we find
\[
 dx_i=w(db_i+b_i\,d\log w)\in\Omega_Y^1(\log D)(-D'),
\]
so $dx_i$ supplies the extra vanishing required when the order
increases by one. Since $d$ preserves each logarithmic twist, the
formula extends across $D$ by torsion-freeness. The left and right
actions of $p$th powers on operators agree, and $d$ kills Frobenius
scalars. Thus the differential on $F_{Y*}K$ is
$\mathcal O_{Y^{(1)}}$-linear. The assertion follows from
$F_B\circ\nu=\nu^{(1)}\circ F_Y$ and exactness of finite pushforward.
\end{proof}

\subsection{Coefficient maps and the choice of target}\label{subsec:coefficient-maps}

To extend the pole isomorphism across $E$, we recover the Frobenius
coefficients of a pole separately. For $\alpha\in\mathcal B_p$ put
$\beta=(p-1)\mathbf1-\alpha$, where $\mathbf1=(1,\ldots,1)$.
Multiplication by $x^\alpha$ followed by the Frobenius trace on
top forms selects the coefficient of $x^\beta$. Moving the derivatives
onto $x^\alpha$ under the trace suggests the map
\[
 \Psi_\alpha(u\xi^\gamma)=g^*(\partial_x^\gamma x^\alpha)\,u,
 \qquad V_\alpha=ps_\alpha D'.
\]
Here we differentiate on $U$ and pull the resulting polynomial
back by $g\colon Y_U\to U$. We first check that the product has
the twist required for Cartier.

\begin{lemma}[Coefficient maps]\label{lem:coefficient}
Each $\Psi_\alpha$ maps $K^{-q}$ to
$\Omega_Y^{m-q}(\log D)(V_\alpha)$ and satisfies
$d\Psi_\alpha=\Psi_\alpha\nabla$. In degree zero these maps induce
Cartier maps
\[
 F_{Y*}K^0\longrightarrow
 \omega_{Y^{(1)}}(D+\lfloor s_\alpha D'\rfloor)
\]
annihilating the boundaries.
\end{lemma}
\begin{proof}
Unless $\gamma\le\alpha$ componentwise, $\partial_x^\gamma x^\alpha=0$.
Otherwise
\[
 g^*(\partial_x^\gamma x^\alpha)
 =\frac{\alpha!}{(\alpha-\gamma)!}\prod_i(g^*x_i)^{\alpha_i-\gamma_i},
 \qquad \alpha!=\prod_i\alpha_i! .
\]
Each $g^*x_i$ vanishes to order at least $e_\lambda$ along
$D_\lambda$. Hence the function multiplying $u$ vanishes along
$(|\alpha|-|\gamma|)D'=V_\gamma-V_\alpha$. This takes the twist
$V_\gamma$ of $u$ in \eqref{coordinate} to $V_\alpha$.
Suppressing pullbacks from $U$, the product rule gives
\[
 d\bigl((\partial_x^\gamma x^\alpha)u\bigr)
 =(\partial_x^\gamma x^\alpha)\,du+
   \sum_i(\partial_x^{\gamma+e_i}x^\alpha)\,dx_i\wedge u ,
\]
which is $\Psi_\alpha\nabla(u\xi^\gamma)$ by \eqref{coordinate}.
Thus boundaries map to exact top forms in $K_{V_\alpha}^\bullet$.
Apply Lemma~\ref{lem:di}\textup{(iii)}, using $\lfloor V_\alpha/p\rfloor
=\lfloor s_\alpha D'\rfloor$.
\end{proof}

We next identify the summand of $F_{B*}Q$ corresponding to
$x^\beta$. Put $l_\alpha=-1-\lfloor s_\alpha\rfloor$.
Over $B_U^{(1)}$ we suppress $(1)$ on $M_a$ and $G_a$.

\begin{lemma}[Frobenius basis on the blowup]\label{lem:pole-basis}
On $B_U^{(1)}$ we have
\[
 \begin{aligned}
 \bigoplus_{\beta\in\mathcal B_p}
 \mathcal O_{B^{(1)}}(-\lfloor|\beta|/p\rfloor A)
 &\xrightarrow{\ \sim\ } F_{B*}\mathcal O_B,
 & (h'_\beta)_\beta&\longmapsto\sum_\beta x^\beta F_B^\sharp(h'_\beta).
 \end{aligned}
\]
Tensoring with $\mathcal L$ and indexing by
$\alpha=(p-1)\mathbf1-\beta$ gives
\[
 F_{B*}Q=\bigoplus_{\alpha\in\mathcal B_p}Q_\alpha,\qquad
 Q_\alpha=M_0(l_\alpha A).
\]
\end{lemma}
\begin{proof}
Locally let $h$ define $H$ and let $\Omega$ generate $\omega_B$.
The residue of $\Omega/h$ generates $\omega_H$, so the residue
of $v\Omega/h$ extends to $Y$ precisely when $v\in I$.
In these frames Frobenius pullback takes $I^{(1)}/(h')$ to
$I^{[p]}/(h^p)$ by flatness. By adjunction and Lemma~\ref{lem:ambient},
$\mathcal L\simeq M_0((n-2)A)$ in the trivialization by $dx'$.

Since $x^\beta$ has order $|\beta|$ along $E$ and Frobenius
multiplies orders by $p$, the rational coefficient $h'_\beta$
may have a pole of order at most $\lfloor|\beta|/p\rfloor$ along
$E^{(1)}$. To check that these coefficients give a basis, write
$|\beta|=pa+b_0$ with $0\le b_0<p$. On the chart $t=x_j$ the
frame $(t')^{-a}$ maps to $t^{b_0}\prod_{i\ne j}y_i^{\beta_i}$.
With the other indices fixed, $b_0$ runs through $0,\ldots,p-1$
as $\beta_j$ does. Thus the images are exactly the Frobenius basis
in $t$ and the $y_i$.
Now $|\beta|=(n-1)p+ps_\alpha$, so
$n-2-\lfloor|\beta|/p\rfloor=l_\alpha$. The projection formula
gives the second assertion.
\end{proof}

Lemma~\ref{lem:pole-basis} gives the full coefficient space $Q_\alpha$.
We now impose the vanishing required by Cartier in
Lemma~\ref{lem:coefficient}. Write $s=s_\alpha$ and $l=l_\alpha$,
and for $s\notin\mathbb Z$ put $a=a_\alpha=-s-l\in(0,1)$.

\begin{lemma}[The target sheaf]\label{lem:pole-target}
For nonintegral $s$ the Cartier target satisfies
\begin{equation}\label{target}
 Q'_\alpha:=\nu^{(1)}_*\omega_{Y^{(1)}}(D+\lfloor sD'\rfloor)
 =M_a(lA)\subset Q_\alpha=M_0(lA)
\end{equation}
with quotient $G_a(lA)$. For integral $s$ take $Q'_\alpha=Q_\alpha$.

The $Q'_\alpha$ define a subsheaf $Q'\subseteq F_{B*}Q$ equal to
$F_{B*}Q$ off $E^{(1)}$. Neither $Q$ nor $Q'$ has nonzero sections
supported on the exceptional divisor. The sheaves on $Y^{(1)}$
defining $Q_\alpha$ and $Q'_\alpha$ are $\nu^{(1)}_*$-acyclic.
For $s<0$ we also have $H^i(B_U^{(1)},Q'_\alpha)=0$ for $i>0$.
\end{lemma}
\begin{proof}
Along a component of $D'$ of multiplicity $e$, the sheaf
$\omega_{Y^{(1)}}(-lD')$ defining $Q_\alpha$ requires order at
least $le$. By Lemma~\ref{lem:coefficient} the Cartier image has
order at least $-1-\lfloor se\rfloor$. For nonintegral $s$
the denominator of $a$ is $p>e$, so $ae\notin\mathbb Z$ and
\[
 1+\lfloor se\rfloor=1-le-\lceil ae\rceil=-le-\lfloor ae\rfloor .
\]
The additional vanishing is $\lfloor ae\rfloor$. Pushing forward
and using $\nu^*A=-D'$ gives \eqref{target}.

For integral $s$ we have $D+sD'\le(1+s)D'=-lD'$, so the
Cartier target is contained in $\omega_{Y^{(1)}}(-lD')$.
Taking $Q'_\alpha=Q_\alpha$ keeps all summands in the family
$M_c(lA)$ with $0\le c<1$. The quotients are supported on
$E^{(1)}$, so the sum of the $Q'_\alpha$ glues to $F_{B*}Q$
off $E^{(1)}$.

For local equations $t,u$ of $E,H$, trivializing the line bundle
embeds $Q$ in $\mathcal O_B/(u^p)$. Since $u$ is a nonzerodivisor
modulo $t$, the relation $tz=u^pb$ implies $b=tb_1$, hence
$z=u^pb_1$. Thus $t$ acts injectively on $Q$, and $t'$ acts
injectively on $Q'$ through $t^p$.

The sheaf defining $Q'_\alpha$ is
$\omega_{Y^{(1)}}(-\lfloor cD'\rfloor-lD')$, where $c=a$ for
nonintegral $s$ and $c=0$ otherwise. Taking $c=0$ always gives
the sheaf defining $Q_\alpha$. The twist $-lD'$ comes from $lA$,
so the projection formula and Lemma~\ref{lem:kv}, specialized as
in Lemma~\ref{lem:geometric-specialization}, give the vanishing for
$\nu^{(1)}$. For $s<0$ we have $0\le l\le n-2$. Applying
Lemma~\ref{lem:kv} to $g^{(1)}$ with parameter $c+l$ and using Leray over the
affine base $U^{(1)}$ proves the last assertion.
\end{proof}

\subsection{Construction of the comparison map}\label{subsec:build-phi}

\begin{lemma}[Local comparison and compatibility]\label{lem:pole-compat}
The coefficient maps of Lemma~\ref{lem:coefficient} followed by
Cartier induce a morphism
\[
 \Phi_U\colon (F_{B*}C)|_{B_U^{(1)}}\longrightarrow Q'|_{B_U^{(1)}} .
\]
On $U^{(1)}\setminus\{o^{(1)}\}$ it agrees with the Frobenius
direct image of the twisted pole isomorphism of
Lemma~\ref{lem:pole-transfer}.
\end{lemma}
\begin{proof}
Let $\operatorname{Cart}_{V_\alpha}$ denote top Cartier with twist
$V_\alpha$. On $F_{Y*}K^0$ we use the map
\[
 u\xi^\gamma\longmapsto
 \bigl(\operatorname{Cart}_{V_\alpha}
          (\Psi_\alpha(u\xi^\gamma))\bigr)_{\alpha\in\mathcal B_p}.
\]
For integral weights we compose with the inclusion of
Lemma~\ref{lem:pole-target}. By Lemma~\ref{lem:coefficient} these
maps kill boundaries. Thus we have a map of complexes from
$F_{Y*}K$ to the sum of the sheaves defining $Q'_\alpha$ in
degree zero. Applying $R\nu^{(1)}_*$ and using
Lemma~\ref{lem:transfer-form} for the source and the vanishing of
higher direct images in Lemma~\ref{lem:pole-target} for the target
gives $\Phi_U$.

It remains to identify its components on the overlap. Write a
pole class there as $[N/f^p]$, with $N$ regular, and expand
\[
 N=\sum_{\delta\in\mathcal B_p}x^\delta F_Z^\sharp(h'_\delta).
\]
By Lemma~\ref{lem:pole-basis} the $\alpha$-component corresponds to
$\beta=(p-1)\mathbf1-\alpha$. In the trivialization by $dx'$,
this component is the residue of $h'_\beta\,dx'/f'$. Indeed,
\[
 \operatorname{Res}_{X^{(1)}}\operatorname{Tr}_F
       \left(x^\alpha\frac{N\,dx}{f^p}\right)
 =\operatorname{Res}_{X^{(1)}}\left(\frac{h'_\beta\,dx'}{f'}\right).
\]
The factor $1/f'$ comes out of the trace since $F_Z^\sharp(f')=f^p$.
Cartier selects the unique $\delta\in\mathcal B_p$ with
$\alpha_i+\delta_i\equiv p-1\pmod p$ for every $i$, namely $\beta$.
Changing $N$ by a multiple of $f^p$ adds only a regular form
before taking the residue.

Now take the pole class of $u\xi^\gamma$ under
Lemma~\ref{lem:pole-transfer}, where
$u=\operatorname{Res}_X(v\,dx/f)$. After multiplication by $dx$
the right action gives $(-1)^{|\gamma|}\partial_x^\gamma(v/f)\,dx$.
To move the derivatives onto $x^\alpha$, use
\[
 \operatorname{Tr}_F(a\,\partial_{x_i}b\,dx)
 =-\operatorname{Tr}_F((\partial_{x_i}a)b\,dx),
\]
since $\partial_{x_i}(ab)\,dx$ is exact after inverting $f$.
The signs cancel, leaving a simple pole. Commuting Cartier with
residue by Lemma~\ref{lem:di}\textup{(iii)} gives
\[
 \begin{aligned}
 \operatorname{Res}_{X^{(1)}}\operatorname{Tr}_F
 \left(x^\alpha(-1)^{|\gamma|}\partial_x^\gamma(v/f)\,dx\right)
 &=\operatorname{Res}_{X^{(1)}}\operatorname{Tr}_F
 \left((\partial_x^\gamma x^\alpha)\frac{v\,dx}{f}\right)\\
 &=\operatorname{Cart}_X\bigl((\partial_x^\gamma x^\alpha)u\bigr),
 \end{aligned}
\]
where $\operatorname{Cart}_X$ denotes Cartier on top forms on the
smooth locus of $X$. The last expression is exactly the
$\alpha$-component of $\Phi_U$. Both complexes on the overlap have
cohomology only in degree zero, so the two morphisms agree.
\end{proof}

\begin{proof}[Proof of Proposition~\ref{prop:comparison}\textup{(i)}]
Lemma~\ref{lem:pole-target} gives $Q'$ and shows that it has no
$E^{(1)}$-torsion. By Lemma~\ref{lem:pole-compat}, $\Phi_U$ and
the Frobenius direct image of the pole isomorphism agree on the
overlap. The Mayer--Vietoris sequence for morphisms glues them
to $\Phi$, uniquely since $\operatorname{Ext}^{-1}$ vanishes there.
As $\Phi$ is an isomorphism off $E^{(1)}$, its cone is supported
on $E^{(1)}$.
\end{proof}

\subsection{A uniform order bound for positive cohomology}\label{subsec:positive-cohom}

The map $\Phi$ uses every $\alpha\in\mathcal B_p$. For the
cohomology calculation in Proposition~\ref{prop:comparison}\textup{(ii)}
we can use the same order bound in every degree of \eqref{coordinate}.
Let $J^{-q}\subset K^{-q}$ be the sum of the terms with
$|\gamma|>p-n$.

\ifdim\dimexpr\pagegoal-\pagetotal\relax<6\baselineskip\newpage\fi
\begin{lemma}[Truncation and splitting]\label{lem:common-cutoff}
The $J^{-q}$ form a subcomplex $J\subset K$.
On $Y_U^{(1)}$ the coefficient maps give an isomorphism of complexes
\[
 F_{Y*}(K/J)\simeq
 \bigoplus_{s_\alpha\ge0}(F_{Y*}K_{V_\alpha}^\bullet)[m].
\]
For $i>0$ replacing $K$ by $K/J$ changes the dimension of
$\mathbb H^i(Y_U,K)$ by $O(p^{n-1})$.
\end{lemma}
\begin{proof}
The differential in \eqref{coordinate} never lowers operator order,
so it preserves $J$. The smallest order bound $p-1-q$ is $p-1-m=p-n$.
For $|\gamma|=p-n+h$ in $J$, $1\le h\le n-1$, the twist is
$-hD'$ and there are $\binom{p+h-1}{n-1}=O(p^{n-1})$ monomials.
The positive cohomology of each such sheaf of forms is uniformly
bounded by Lemma~\ref{lem:geometric-specialization}.

In total degree $i>0$, the first page for $J$ consists of
$H^{i+q}(Y_U,J^{-q})$, all in positive cohomological degrees.
Hence $\dim\mathbb H^i(Y_U,J)=O(p^{n-1})$. Applying this bound in
degrees $i$ and $i+1$ gives the error estimate by the long exact
sequence.

For $s_\alpha\ge0$ we have $|\alpha|\le p-n$, so $\Psi_\alpha$
kills $J$. On $K/J$ the rows (indexed by $\alpha$) and columns
(indexed by $\gamma$) both range over multi-indices of total degree
at most $p-n$. Ordering by total degree gives a triangular matrix.
$\partial_x^\gamma x^\alpha=0$ unless $\gamma\le\alpha$, and the
diagonal entries $\alpha!$ are units. Lemma~\ref{lem:coefficient}
therefore gives the isomorphism, with the factor $(-1)^{mq}$ in
degree $-q$ to account for the shifted differential.
\end{proof}

\begin{proof}[Proof of Proposition~\ref{prop:comparison}\textup{(ii)}]
By Lemmas~\ref{lem:transfer-form} and~\ref{lem:common-cutoff}
the summands with $s_\alpha\ge0$ give the source dimension up to
$O(p^{n-1})$. Since $m<p$ and the pair lifts by
Lemma~\ref{lem:geometric-specialization}, Lemma~\ref{lem:di}\textup{(ii)--(iii)} gives
\[
 (F_{Y*}K_{V_\alpha}^\bullet)[m]\simeq
 \bigoplus_{q=0}^m\Omega_{Y^{(1)}}^{m-q}(\log D)(\lfloor s_\alpha D'\rfloor)[q].
\]
For $0<s_\alpha<1$ the term $q=0$ defines $Q'_\alpha$. Thus
\eqref{target} and Leray give
\[
 h^i\bigl(Y_U^{(1)},\omega_{Y^{(1)}}(D+\lfloor s_\alpha D'\rfloor)\bigr)
 =h^i(B_U^{(1)},Q'_\alpha).
\]
The top terms cancel weight by weight. The terms with $q>0$
sum to $R_i$ since $[q]$ shifts the degree to $i+q$ and Frobenius
twist preserves dimensions.

There are $\binom{p-1}{n-1}$ indices with $s_\alpha=0$.
For these, $V_\alpha=0$ and $l_\alpha=-1$, so fixed twists
contribute $O(p^{n-1})$ on both sides. Negative weights are
absent from $K/J$, and for these weights $H^i(Q'_\alpha)=0$ by
Lemma~\ref{lem:pole-target}. Subtracting the target gives the formula.
\end{proof}

\section{Two computations of the Euler characteristic}\label{sec:rr}

Put $\mathcal C=F_{B*}C$ and $\mathcal V=\operatorname{Cone}(\Phi)$.
We use the distinguished triangle
\[
 \mathcal C\xrightarrow{\Phi} Q'\longrightarrow\mathcal V
          \longrightarrow\mathcal C[1].
\]
Since $\Phi$ is an isomorphism off $E^{(1)}$, we can compare
a global calculation on $B^{(1)}$ with a local one on $B_U^{(1)}$.
On the latter open set write
\[
 \Phi_i\colon\mathbb H^i(B_U^{(1)},\mathcal C)\longrightarrow
 H^i(B_U^{(1)},Q'),\qquad D_p=\dim_k\operatorname{coker}\Phi_0 .
\]
For nonintegral $s_\alpha$ write $-s_\alpha=l_\alpha+a_\alpha$
as in \eqref{target}.

\ifdim\dimexpr\pagegoal-\pagetotal\relax<17\baselineskip\newpage\fi
\begin{proposition}[Global and local formulas]\label{prop:rr}
On the projective model,
\begin{equation}\label{eq:global}
 \chi(\mathcal V)=\frac{p^n}{n!}\bigl(\mu-(d-1)^n\bigr)
 -\sum_{\alpha:\,s_\alpha\notin\mathbb Z} Q_{a_\alpha,n}(l_\alpha)
 +O(p^{n-1}).
\end{equation}
On $B_U^{(1)}$ the same integer is given by
\begin{equation}\label{lower}
 \chi(\mathcal V)=D_p+
 \sum_{\alpha:\,s_\alpha>0}L(s_\alpha)+O(p^{n-1}).
\end{equation}
Both error terms are uniform over the geometric fibers.
\end{proposition}

\noindent\emph{Plan of the proof of Proposition~\ref{prop:rr}.}
We prove the local formula \eqref{lower} first, at the end of
Section~\ref{subsec:local-formula}. The boundary estimate controls
$\ker\Phi_0$ and the negative hypercohomology of $\mathcal C$.
This leaves $D_p$ and the differences in positive degrees given by
Proposition~\ref{prop:comparison}\textup{(ii)}.
For the global formula we compare $\chi(\mathcal C)$ and $\chi(Q')$
with the Euler characteristic of the same sheaf of poles.
We compute the former by smoothing $X$ in
Section~\ref{subsec:global-source} and the latter by Frobenius
coefficients in Section~\ref{subsec:global-target}. Subtraction
at the end of that section proves \eqref{eq:global}.

\subsection{The local formula}\label{subsec:local-formula}
Throughout this subsection we take cohomology on $B_U^{(1)}$.
In degree zero we must estimate $\ker\Phi_0$ separately, since
the source and target of $\Phi_0$ can both be infinite dimensional.

\begin{lemma}[Local kernel bound]\label{lem:local-kernel}
We have
\[
 \dim\ker\Phi_0+\sum_{i<0}\dim\mathbb H^i(\mathcal C)=O(p^{n-1}).
\]
\end{lemma}
\begin{proof}
In the spectral sequence
\[
 E_2^{b,c}=H^b(\mathcal H^c\mathcal C)
          \Longrightarrow\mathbb H^{b+c}(\mathcal C),
\]
all terms with $c\ne0$ have dimension $O(p^{n-1})$ by
Proposition~\ref{prop:boundary} and finiteness of Frobenius.
The range of bidegrees is bounded independently of $p$.
This proves the bound in negative degrees. In degree zero the
kernel of the edge map
$e\colon\mathbb H^0(\mathcal C)\to H^0(\mathcal H^0\mathcal C)$
has graded pieces $E_\infty^{b,-b}$ for $b>0$, so the same bound applies.

Since $\Phi$ is an isomorphism off $E^{(1)}$ and $Q'$ has no
$E^{(1)}$-torsion by Lemma~\ref{lem:pole-target},
\[
 \ker\mathcal H^0(\Phi)
 =\mathcal H^0_{E^{(1)}}(\mathcal H^0\mathcal C)
 =F_{B*}\mathcal H^0_E(\mathcal H^0 C).
\]
Here a local equation $t'$ acts by $t^p$. Naturality gives
$\Phi_0=H^0(\mathcal H^0(\Phi))\circ e$, hence
\[
 \dim\ker\Phi_0\le\dim\ker e+h^0(\ker\mathcal H^0(\Phi))
 =O(p^{n-1})
\]
by Proposition~\ref{prop:boundary}.
\end{proof}

\begin{proof}[Proof of Proposition~\ref{prop:rr}, formula~\eqref{lower}]
By Proposition~\ref{prop:comparison}\textup{(i)}, $\mathcal V$ is
supported on $E^{(1)}\subset B_U^{(1)}$. Restriction to $B_U^{(1)}$
therefore preserves its hypercohomology.
The triangle defining $\mathcal V$ gives short exact sequences
\[
 0\to\operatorname{coker}\Phi_i\to\mathbb H^i(\mathcal V)
   \to\ker\Phi_{i+1}\to0 .
\]
Proper support makes all three terms finite dimensional.
For $i\ne0$ the source and target of $\Phi_i$ are also finite
dimensional, since the two derived direct images on the affine base
$U^{(1)}$ have cohomology in degree $i$ supported at $o^{(1)}$.
The cokernel of $\Phi_i$ contributes in degree $i$ and the kernel
in degree $i-1$. By Lemma~\ref{lem:local-kernel},
\[
 \chi(\mathcal V)=D_p+\sum_{i>0}(-1)^{i+1}
 \bigl(\dim\mathbb H^i(\mathcal C)-h^i(Q')\bigr)+O(p^{n-1}).
\]
Proposition~\ref{prop:comparison}(ii) gives $R_i+O(p^{n-1})$
for each difference. The range of $i$ is bounded, and
$\sum_{i>0}(-1)^{i+1}R_i=\sum_{s_\alpha>0}L(s_\alpha)$
by the definition of $L$ and base change in
Lemma~\ref{lem:geometric-specialization}.
\end{proof}

\subsection{The source on the projective model}\label{subsec:global-source}
Denote the Euler characteristic of the sheaf of pole classes on $Z$ by
\[
 L_p=\chi_Z\bigl(\mathcal O_Z(pX)/\mathcal O_Z\bigr).
\]
Put $\mathcal E_u=\omega_Z^{-1}\otimes\operatorname{Sym}^u\mathcal T_Z$.
Let $i\colon X_*\hookrightarrow Z$ be the hypersurface obtained by
homogenizing $f-\varepsilon$ over $\mathbb C$ in the same degree as
$X$, with $0<|\varepsilon|\ll1$.

\begin{lemma}[Smooth reference value]\label{lem:smooth-reference}
For the smoothing $i\colon X_*\hookrightarrow Z$ we have
\[
 \sum_{\substack{0\le q\le m,\ u\ge0\\q+u<p}}(-1)^q
 \chi_{X_*}\!\left(\Omega_{X_*}^{m-q}\otimes i^*\mathcal E_u\right)=L_p .
\]
\end{lemma}
\begin{proof}
Since $o$ is an isolated critical point, the nearby nonzero levels
of $f$ are smooth near $o$. On the complement of a small neighborhood
of $o$, smoothness follows by compactness from that of $X$ away
from $o$.
Write $\mathcal N_*=\mathcal O_{X_*}(X_*)$. By adjunction,
$\Omega_{X_*}^{m-q}\otimes i^*\omega_Z^{-1}
\simeq\bigwedge^q\mathcal T_{X_*}\otimes\mathcal N_*$.
Let $K_0(X_*)$ be the Grothendieck ring of vector bundles on $X_*$.
In $K_0(X_*)[[t]]$ the normal sequence gives
\[
 \left(\sum_q(-t)^q[\textstyle\bigwedge^q\mathcal T_{X_*}]\right)
 \left(\sum_{u\ge0}t^u[\operatorname{Sym}^u i^*\mathcal T_Z]\right)
 =\sum_{j\ge0}t^j[\mathcal N_*^{\otimes j}],
\]
since the exterior and symmetric power series of $\mathcal T_{X_*}$
cancel. Taking the coefficient of $t^j$ and tensoring by $\mathcal N_*$
gives
\[
 \sum_{q+u=j}(-1)^q[\Omega_{X_*}^{m-q}\otimes i^*\mathcal E_u]
 =[\mathcal O_{X_*}((j+1)X_*)].
\]
After pushforward the right side is the class of
$\mathcal O_Z((j+1)X_*)/\mathcal O_Z(jX_*)$.
Summing Euler characteristics for $0\le j<p$ gives
$\chi_Z(\mathcal O_Z(pX_*))-\chi_Z(\mathcal O_Z)=L_p$ since $X_*\sim X$.
\end{proof}

\begin{lemma}[Source correction]\label{lem:source-correction}
We have
\[
 \chi(\mathcal C)=L_p-\bigl(\mu+(-1)^m\bigr)\binom pn+O(p^{n-1}).
\]
\end{lemma}
\begin{proof}
To compute $\chi(\mathcal C)=\chi(C)$, filter each term of the transfer
complex by operator order. On symbols the two
actions of functions agree, so Lemma~\ref{lem:transfer-form} gives
\[
 \operatorname{Sym}^u(\mathcal T_B(-\log E))\otimes\mathcal L_p
 \simeq b^*\mathcal E_u\otimes\mathcal O_B((u+n-p)A).
\]
Since $u\le p-1-q$ and $\nu^*A=-D'$, the projection formula yields
\[
 \chi(\mathcal C)=
 \sum_{\substack{0\le q\le m,\ u\ge0\\q+u<p}}(-1)^q
 \chi_Y\!\left(\Omega_Y^{m-q}(\log D)((p-n-u)D')\otimes g^*\mathcal E_u\right).
\]
For fixed $(p,u,q)$ the bundle extends over the smooth projective
family, so we can compute its Euler characteristic over $\mathbb C$.

Subtract the smooth sum of Lemma~\ref{lem:smooth-reference} order by
order. For $0\le u\le p-n$ all $q=0,\ldots,m$ occur. With $z_i$ the
Chern roots of $\Omega_Y^1(\log D)$,
\[
 \sum_{q=0}^m(-1)^q\operatorname{ch}\bigl(\Omega_Y^{m-q}(\log D)\bigr)
 =\prod_{i=1}^m(e^{z_i}-1).
\]
For fixed $u$ the bundle $g^*\mathcal E_u\otimes
\mathcal O_Y((p-n-u)D')$ is independent of $q$. Since the product
starts in codimension $m=\dim Y$, only the rank of this bundle
and the constant term of the Todd class contribute to
Riemann--Roch. The sum at order $u$ is
\[
 \operatorname{rank}\mathcal E_u\int_Y c_m(\Omega_Y^1(\log D))
 =(-1)^m\binom{u+n-1}{n-1}\chi_{\rm top}(X\setminus\{o\}).
\]
Indeed the residue sequence gives
$c(\mathcal T_Y(-\log D))=c(\mathcal T_Y)\prod_\lambda(1+[D_\lambda])^{-1}$.
Expanding each factor as $1-[D_\lambda]/(1+[D_\lambda])$ and applying
adjunction and Gauss--Bonnet to the intersections gives
$\int_Y c_m(\mathcal T_Y(-\log D))=\chi_{\rm top}(Y\setminus D)$
by inclusion-exclusion. Dualizing gives the sign $(-1)^m$.

On $X_*$ the same calculation replaces $X\setminus\{o\}$ by $X_*$.
Outside a Milnor ball the smoothing is locally trivial by transversality
and Ehresmann's theorem. Inside, the punctured central fiber retracts
onto its odd-dimensional link of Euler characteristic zero, while
the nearby fiber is homotopy equivalent to a bouquet of $\mu$
$m$-spheres \cite[Thms.~5.11, 6.5 and~7.2]{Milnor}. The local degree
of the gradient equals the Jacobian colength since the gradient is
a finite flat map of smooth germs of equal dimension. Thus
$\chi_{\rm top}(X_*)-\chi_{\rm top}(X\setminus\{o\})=1+(-1)^m\mu$.
Summing over $0\le u\le p-n$, we find that these orders contribute
\[
 -\bigl(\mu+(-1)^m\bigr)\sum_{u=0}^{p-n}\binom{u+n-1}{n-1}
 =-\bigl(\mu+(-1)^m\bigr)\binom pn
\]
to $\chi(\mathcal C)-L_p$.

For the remaining orders $u=p-n+h$, $1\le h\le m$, we have
$0\le q\le m-h$ and the fixed twist $-hD'$.
Put $r=m-q$. In the Grothendieck group $G_0(Z\setminus\{o\})$
of coherent sheaves, the restrictions of
$Rg_*\Omega_Y^r(\log D)(-hD')$ and $i_*\Omega_{X_*}^r$
both have class
\[
 (1-[\mathcal O_Z(-X)])\sum_{a=0}^r(-1)^a[\Omega_Z^{r-a}(-aX)].
\]
Indeed both divisors are smooth there, so this follows from their
conormal sequences and $X_*\sim X$. By localization
\cite[II, Application~6.4.2]{Weibel}, the difference on $Z$ is a
multiple of $[\mathcal O_o]$ depending only on $r,h$. Tensoring by
$\mathcal E_u$ multiplies this class by
$\operatorname{rank}\mathcal E_u=O(p^{n-1})$. The number of pairs
$(r,h)$ is bounded independently of $p$.
\end{proof}

\subsection{The target and the global formula}\label{subsec:global-target}

\begin{lemma}[Target correction]\label{lem:target-correction}
We have
\[
 \begin{aligned}
 \chi(Q')={}&L_p-(-1)^m\binom pn-\binom{p(d-1)+n-1}n\\
 &-\sum_{\alpha:\,s_\alpha\notin\mathbb Z}Q_{a_\alpha,n}(l_\alpha)
 +O(p^{n-1}).
 \end{aligned}
\]
\end{lemma}
\begin{proof}
First compute $\chi(Q)$. Put $\mathcal N=\mathcal O_B/I$,
$\mathcal P_*=\mathcal O_B(p(H-A))$ and $c=p(d-1)$.
Flatness of Frobenius gives
\[
 \begin{aligned}
 0&\to I^{[p]}\otimes\mathcal P_*\to\mathcal P_*
     \to F_B^*(\mathcal N^{(1)})\otimes\mathcal P_*\to0,\\
 0&\to\mathcal O_B(-pA)\to I^{[p]}\otimes\mathcal P_*\to Q\to0 .
 \end{aligned}
\]
Since $H-A=b^*X+(d-1)A$ and $b^*\mathcal O_Z(pX)$ is trivial
on $B_U\supset\operatorname{Supp}\mathcal N$, we obtain
\[
 \chi(Q)=\chi(\mathcal P_*)-\chi(\mathcal O_B(pE))
 -\chi_B\bigl(F_B^*(\mathcal N^{(1)})\otimes\mathcal O_B(cA)\bigr).
\]

By Lemma~\ref{lem:ambient}, the first term is
$\chi_Z(\mathcal O_Z(pX))-\binom{c+n-1}n$, since the binomial
coefficient is the colength of $\mathfrak m_o^c$. For the second,
filter $\mathcal O_B(pE)$ by $\mathcal O_B(jE)$ to obtain
\[
 \begin{aligned}
 \chi_B(\mathcal O_B(pE))-\chi_Z(\mathcal O_Z)
 &=\sum_{j=1}^p\chi_E(\mathcal O_E(-j))\\
 &=(-1)^m\sum_{j=1}^p\binom{j-1}m=(-1)^m\binom pn .
 \end{aligned}
\]

For the last term, $\mathcal N=F_{0,n}\otimes\omega_H^{-1}$
near $E$. Adjunction gives $\omega_H\simeq\mathcal O_H((d-n+1)A)$
there, hence $\mathcal N((d-1)A)\simeq F_{0,n}((n-2)A)$.
Since $c=p(d-1)$, the projection formula for $F_B$ and
Lemma~\ref{lem:pole-basis} give
\[
 \chi_B\bigl(F_B^*(\mathcal N^{(1)})\otimes\mathcal O_B(cA)\bigr)
 =\sum_{\beta\in\mathcal B_p}
 \chi\!\left(F_{0,n}\bigl((n-2-\lfloor|\beta|/p\rfloor)A\bigr)\right).
\]
Base change along the automorphism $c\mapsto c^p$ of $k$
preserves Euler characteristics.

For $\beta=(p-1)\mathbf1-\alpha$ the twist is $l_\alpha$.
Exactly $p^{n-1}$ indices have integral weight, since
$|\alpha|+n\equiv0\pmod p$ determines the last entry given the others.
As $-1\le l_\alpha\le n-2$, their contribution is $O(p^{n-1})$
by Lemma~\ref{lem:geometric-specialization}.

By \eqref{target}, the quotient $F_{B*}Q/Q'$ is supported on $E^{(1)}$
and has one summand $G_{a_\alpha,n}(l_\alpha A)$ for each nonintegral
weight. Passing to $Q'$ subtracts their Euler characteristics.
For $(a,l)=(a_\alpha,l_\alpha)$ the sequence
$0\to G_{a,n}\to F_{a,n}\to F_{0,n}\to0$ gives
\[
 \chi(F_{0,n}(lA))+\chi(G_{a,n}(lA))=Q_{a,n}(l).
\]
Combining the two corrections and using $\chi(F_{B*}Q)=\chi(Q)$
proves the formula.
\end{proof}

\begin{proof}[Proof of Proposition~\ref{prop:rr}, formula~\eqref{eq:global}]
The defining triangle gives $\chi(\mathcal V)=\chi(Q')-\chi(\mathcal C)$.
Substitute the expressions in Lemmas~\ref{lem:source-correction}
and~\ref{lem:target-correction}.
The terms $L_p$ and $-(-1)^m\binom pn$ cancel. The sectional sum
occurs only in $\chi(Q')$, with a minus sign. The remaining terms give
\[
 \mu\binom pn-\binom{p(d-1)+n-1}n
 =\frac{p^n}{n!}\bigl(\mu-(d-1)^n\bigr)+O(p^{n-1}).
\]
This completes the proof of Proposition~\ref{prop:rr}.
\end{proof}

\section{The sectional bound and the equality criterion}\label{sec:end}

\subsection{Pairing terms with the same remainder}\label{subsec:summation}
The expansion \eqref{eq:flags} has nonnegative coefficients for
$l\ge0$ and alternating signs for $l=-1$. To treat this last twist
we pair its contribution in \eqref{eq:global} with the corresponding
term of \eqref{lower}.

Put $\Delta_\mu=\mu-(d-1)^n$. For $1\le r<p$ write $a=r/p$ and set
\[
 N_l(r)=\#\bigl\{u\in\{1,\ldots,p\}^n:\ \textstyle\sum_i u_i=(l+1)p+r\bigr\}
 \qquad(-1\le l\le n-2).
\]
Define the weights
\[
 \begin{aligned}
 M_{0,p}(r)&=\sum_{l=-1}^{n-2}N_l(r),\qquad
 M_{1,p}(r)=\sum_{l=-1}^{n-2}lN_l(r),\\
 M_{i,p}(r)&=\sum_{l=i}^{n-2}\binom li N_l(r)
 +\mathbf 1_{\{n=4,\,i=2\}}N_{-1}(r)\qquad(2\le i\le n-2).
 \end{aligned}
\]

\begin{lemma}[Discrete sectional bound]\label{lem:discrete-flag}
On every geometric fiber at a sufficiently large good prime,
\begin{equation}\label{eq:residue}
 \begin{aligned}
 \frac{p^n}{n!}\Delta_\mu
 &=D_p+\sum_{r=1}^{p-1}\Bigl[
 N_{-1}(r)\bigl(Q_{a,n}(-1)+L(1-a)\bigr)\\
 &\hspace{4em}+\sum_{l=0}^{n-2}N_l(r)Q_{a,n}(l)\Bigr]+O(p^{n-1}).
 \end{aligned}
\end{equation}
In particular,
\begin{equation}\label{master}
 \frac{p^n}{n!}\Delta_\mu\ge D_p+
 \sum_{r=1}^{p-1}\sum_{i=0}^{n-2} M_{i,p}(r)T_{n-i}(r/p)-O(p^{n-1}).
\end{equation}
The error is uniform in the fiber. All coefficients are nonnegative, with
\[
 M_{0,p}(r)=p^{n-1},\qquad
 M_{1,p}(r)=p^{n-1}\left(\frac{n-2}{2}-\frac rp+\frac n{2p}\right).
\]
\end{lemma}
\begin{proof}
Set $u_i=\alpha_i+1$, so that $s_\alpha=1-\sum_i u_i/p$.
For nonintegral $s_\alpha$, write $\sum_i u_i=(l+1)p+r$ with
$1\le r<p$. Then $-s_\alpha=l+a$, and $s_\alpha>0$ precisely
when $l=-1$. Thus $L(1-a)$ in \eqref{lower} and $Q_{a,n}(-1)$
in \eqref{eq:global} both occur $N_{-1}(r)$ times. Equating the
two expressions in Proposition~\ref{prop:rr} gives \eqref{eq:residue}.

By Lemma~\ref{lem:geometric-specialization} we may evaluate $Q_{a,n}$ and
$L$ over $\mathbb C$. For each multiplicity $e$ of $D'$ we have
$0<e,r<p$, so $ae=re/p$ is nonintegral. Hence
Lemma~\ref{lem:yau-high-cohomology} gives
\[
 Q_{a,n}(-1)+L(1-a)\ge
 T_n(a)-T_{n-1}(a)+\mathbf 1_{\{n=4\}}T_2(a).
\]
Indeed, for $n=4$ the right side is exactly $Q_{a,4}(-1)$ by
\eqref{eq:flags}, and $L(1-a)\ge0$.
Substituting this bound for $l=-1$ and \eqref{eq:flags} for $l\ge0$
in \eqref{eq:residue} gives \eqref{master} upon collecting the
coefficients of $T_{n-i}(a)$. The error remains uniform.

For $\sum_i u_i\equiv r\pmod p$, any $n-1$ coordinates
determine the last. Thus $M_{0,p}(r)=p^{n-1}$, and each coordinate
is uniformly distributed on $\{1,\ldots,p\}$. The ratio
$M_{1,p}(r)/M_{0,p}(r)$ is the mean of $l=\sum_i u_i/p-1-r/p$,
namely $n(p+1)/(2p)-1-r/p$. This is positive since $n\ge4$ and
$r<p$. All other coefficients are sums of nonnegative terms.
\end{proof}

\subsection{Cube volumes and sectional coefficients}\label{subsec:cube}
To approximate the counts at spacing $1/p$, we use the density of
the coordinate sum on the unit cube. Put
\[
 V(t)=\operatorname{vol}\{x\in[0,1]^n:\textstyle\sum_i x_i\le t\},
 \qquad \lambda_l(a)=V'(l+1+a).
\]
In the sums defining $M_{i,p}(r)$ replace $N_l(r)$ by $\lambda_l(a)$
and denote the resulting functions by $v_i(a)$.

\begin{lemma}[Limiting coefficients]\label{lem:cube-weights}
Uniformly for $1\le r<p$ and $0\le i\le n-2$,
\[
 p^{1-n}M_{i,p}(r)=v_i(r/p)+O_n(p^{-1}).
\]
Each $v_i$ is continuous on $[0,1]$ and positive on $(0,1)$.
In particular $v_0(a)=1$ and $v_1(a)=(n-2)/2-a$.
\end{lemma}
\begin{proof}
For $S=(l+1)p+r$ consider the ordered $n$-tuples of positive
integers with sum $S$. Apply inclusion-exclusion to impose $u_i\le p$
on these tuples and $x_i\le1$ on the simplex
$\{x_i\ge0,\ \sum_i x_i\le t\}$. This gives
\[
 \begin{aligned}
 N_l(r)&=\sum_{k=0}^{l+1}(-1)^k\binom nk\binom{S-kp-1}{n-1},\\
 V(t)&=\frac1{n!}\sum_{k=0}^n(-1)^k\binom nk\max(t-k,0)^n .
 \end{aligned}
\]

For $0\le k\le l+1$ put $b=l+1-k+r/p$. Since $0<b<n$,
\[
 p^{1-n}\binom{pb-1}{n-1}
 =\frac{\prod_{j=1}^{n-1}(b-j/p)}{(n-1)!}
 =\frac{b^{n-1}}{(n-1)!}+O_n(p^{-1})
\]
uniformly, including when $pb<n$. Comparing with $V'$ proves
$p^{1-n}N_l(r)=\lambda_l(r/p)+O_n(p^{-1})$, hence the assertion for
$M_{i,p}$. Continuity follows from the formula for $V'$.
Taking $r/p\to a$ in Lemma~\ref{lem:discrete-flag} gives the formulas
for $v_0,v_1$.
For $i\ge2$ every summand in $v_i$ is nonnegative and the term
$l=n-2$ is positive on $(0,1)$, since reflection in the cube gives
$\lambda_{n-2}(a)=\lambda_{-1}(1-a)=(1-a)^{n-1}/(n-1)!$.
\end{proof}

\begin{proposition}[Integral sectional bound]\label{cor:flag}
For any choice of geometric fibers at sufficiently large good primes,
\begin{equation}\label{integrated}
 \frac{\Delta_\mu}{n!}\ge\limsup_{p\to\infty}\frac{D_p}{p^n}
 +\int_0^1\sum_{i=0}^{n-2}v_i(a)T_{n-i}(a)\,da .
\end{equation}
\end{proposition}
\begin{proof}
Divide \eqref{master} by $p^n$. By Lemma~\ref{lem:cube-weights}
the normalized double sum equals
\[
 \frac1p\sum_{r=1}^{p-1}\sum_{i=0}^{n-2}
 v_i(r/p)T_{n-i}(r/p)+O(p^{-1}).
\]
Each $v_i$ is continuous and each $T_j$ is a bounded step function
independent of the fiber. The Riemann sum therefore converges.
Taking the upper limit in \eqref{master} after normalization gives
\eqref{integrated}.
\end{proof}

\begin{proof}[Proof of Theorem~\ref{cor:sectional}]
By Lemma~\ref{lem:yau-sectional-defects}, $T_j(a)=P_j+J_j(a)\ge P_j$.
Dropping the nonnegative terms involving $J_j$ and $D_p$ in
\eqref{integrated} gives
\[
 \Delta_\mu\ge\sum_{i=0}^{n-2}
 \left(n!\int_0^1v_i(a)\,da\right)P_{n-i}.
\]

The integral of $\lambda_l$ is the volume of the slab
$l+1\le\sum x_i\le l+2$ in $[0,1]^n$. Stanley's triangulation
\cite[Theorem~2.1]{LP}, with hypersimplex parameters $(l+2,n+1)$,
gives
\[
 n!\int_0^1\lambda_l(a)\,da=n!\bigl(V(l+2)-V(l+1)\bigr)=E(n,l+1).
\]
Integrating $v_0,v_1$ gives $1,(n-3)/2$, respectively. For $i\ge2$
the defining sum for $v_i$ gives the coefficients in \eqref{eq:coeff},
including $c_{4,2}=E(4,3)+E(4,0)=2$. This proves \eqref{eq:sectional}.
\end{proof}

\begin{sectioncorollary}[A uniform bound for the intermediate sections]\label{cor:uniform-sectional}
For a general flag,
\[
 \Delta_\mu\ge n!P_n+(2^n-n-2)\sum_{j=3}^{n-1}P_j .
\]
\end{sectioncorollary}
\begin{proof}
For $1\le i\le n-3$, the term $l=n-3$ in $v_i$ has coefficient
at least one. The only negative term is $-\lambda_{-1}$ in $v_1$.
Hence $c_{n,i}\ge E(n,n-2)-E(n,0)=2^n-n-2$, using
$E(n,n-2)=E(n,1)=2^n-n-1$. The result follows from \eqref{eq:sectional}.
\end{proof}

\begin{lemma}[Multiplicity correction]\label{lem:flag-correction}
Expanding the $P_j$ in \eqref{eq:sectional} gives the constant term
\[
 (d-1)^n-\sum_{i=0}^{n-2}c_{n,i}\binom d{n-i}
 =\binom{d-1}{n-2}-\mathbf 1_{\{n=4\}}\binom d2 .
\]
\end{lemma}
\begin{proof}
Taking differences of $n!V$ at consecutive integers gives
$E(n,h)=\sum_{k=0}^{h+1}(-1)^k\binom{n+1}k(h+1-k)^n$
for $0\le h<n$. The same differences vanish for $h\ge n$, so
\[
 \sum_{h=0}^{n-1}E(n,h)z^h=(1-z)^{n+1}\sum_{q\ge0}(q+1)^nz^q .
\]
Divide by $(1-z)^{n+1}$ and take the coefficient of $z^{d-2}$.
By symmetry of the Eulerian numbers, putting $l=n-2-h$ gives
\[
 (d-1)^n=\sum_{h=0}^{n-1}E(n,h)\binom{n+d-2-h}n
 =\sum_{l=-1}^{n-2}E(n,l+1)\binom{d+l}n .
\]

For $l\ge0$ expand $\binom{d+l}n=\sum_{i=0}^l\binom li\binom d{n-i}$.
At $l=-1$ use
\[
 \binom{d-1}n=\binom dn-\binom d{n-1}+\binom{d-1}{n-2}.
\]
The coefficients of $\binom dn$ and $\binom d{n-1}$ are $n!$ and
$\sum_l lE(n,l+1)=n!(n-3)/2$, since the mean number of descents
is $(n-1)/2$. The remaining terms for $l\ge0$ give the sums
in \eqref{eq:coeff}, leaving $\binom{d-1}{n-2}$. This gives
\eqref{eq:genera} for $n\ge5$.
For $n=4$ the extra unit in $c_{4,2}$ changes the correction to
$\binom{d-1}2-\binom d2=1-d$, giving \eqref{eq:four}.
\end{proof}

\subsection{Equality forces the singular directions to be finite}

A \emph{singular direction} is a point of
$\Sigma=\operatorname{Sing}V(f_d)\subset E$. We compare two bounds
for $D_p=\dim\operatorname{coker}\Phi_0$. Equality in \eqref{eq:main}
gives an upper bound of order $p^{n-1}$. If also $\dim\Sigma>0$,
jets at a single point of $\Sigma$ give a lower bound of order $p^n$.

\begin{lemma}[Consequences of equality]\label{lem:equality-defects}
Equality in \eqref{eq:main} implies
\begin{equation}\label{eq:vanish-equality}
 P_j=0\quad(2\le j<n),\qquad J_j(a)=0\quad(2\le j\le n,\ 0\le a<1)
\end{equation}
and, uniformly on the geometric fibers,
\begin{equation}\label{eq:dp}
 D_p=O(p^{n-1}).
\end{equation}
\end{lemma}
\begin{proof}
Write $T_j=P_j+J_j$ in \eqref{integrated}. Since $v_0=1$, the term
$\int_0^1 v_0(a)P_n\,da=P_n$ already equals $\Delta_\mu/n!$.
Every other term is nonnegative and must vanish. Positivity of
$v_i$ on $(0,1)$ forces $P_j=0$ for $j<n$. If $J_j(a)>0$ at any
$a<1$, right continuity would give a positive integral against
$v_{n-j}$. This proves \eqref{eq:vanish-equality}.

To obtain the rate in \eqref{eq:dp}, return to the discrete bound
\eqref{master}. Each of the $p-1$ nonzero remainders contributes only
$M_{0,p}(r)T_n(r/p)=p^{n-1}P_n$. Hence
\[
 p^nP_n\ge D_p+(p-1)p^{n-1}P_n-O(p^{n-1}),
\]
which gives the asserted uniform bound.
\end{proof}

Write $B$ for $B_U$. To construct jets we first find a section
of $I((d-2)A)$ that does not vanish at a singular direction.

\begin{lemma}[A section at a singular direction]\label{lem:jet-section}
Assume \eqref{eq:vanish-equality} and $\dim\Sigma>0$. Over
$\mathbb C$ we have $G_{a,n}=0$ for every $0\le a<1$. There exist
$w\in\Sigma$ and $h\in H^0(B,I((d-2)A))$ such that $I_w=\mathcal O_{B,w}$
and $h(w)\ne0$ in the fiber of $\mathcal O_B((d-2)A)$.
\end{lemma}
\begin{proof}

By \eqref{eq:flags} and \eqref{eq:vanish-equality},
$Q_{a,n}(l)=P_n$ for all $0\le a<1$ and $l\in\mathbb Z$.
Since $G_{a,n}=\ker(F_{a,n}\to F_{0,n})$, we obtain
\[
 \chi(G_{a,n}(lA))=0,\qquad \chi(F_{0,n}(lA))=P_n .
\]
Since $A$ is ample on the proper supports, these Hilbert polynomials
give $G_{a,n}=0$ and finite support for $F_{0,n}$. By adjunction,
$F_{0,n}\simeq(\mathcal O_B/I)((d-n+1)A)$. Choose $w\in\Sigma$
outside this finite support, so $I_w=\mathcal O_{B,w}$.

To generate $\mathcal F=I((d-2)A)$ globally, we first prove
$H^i(B,\mathcal F(-iA))=0$ for $i>0$.
Twisting the defining sequence of $I$ by $(d-3)A$ gives
\[
 0\to\mathcal O_B(-3A)\to\mathcal F(-A)
 \to(\nu_*\omega_Y)((n-4)A)\to0 .
\]
The left term has vanishing $H^1$ by Lemma~\ref{lem:ambient} since
$-3\ge1-n$. For the right term use Lemma~\ref{lem:kv} for $\nu$ and
$g$ with parameter $n-4\ge0$, together with the affineness of $U$.

For $2\le i<n$, finite support of $\mathcal O_B/I$ gives
\[
 H^i(B,\mathcal F(-iA))
 \simeq H^i(B,\mathcal O_B((d-2-i)A))=0
\]
by $d-2-i\ge1-n$. For $i\ge n$ use the cover by $n$ affine charts
with affine intersections.

The coordinates $x_i$ generate $\mathcal O_B(A)$. Their locally
split exact Koszul complex gives, by induction on $k\ge0$,
\[
 \begin{gathered}
 H^i(B,\mathcal F((k-i)A))=0\qquad(i>0),\\
 H^0(B,\mathcal F(kA))^{\oplus n}\twoheadrightarrow
 H^0(B,\mathcal F((k+1)A)).
 \end{gathered}
\]
Indeed, tensor the complex by $\mathcal F((k+1-i)A)$. For $i>0$
the induction step uses vanishing in degree $i+j-1$ at position
$-j$ for $1\le j\le n$, since $k+1-i-j=k-(i+j-1)$.
For $i=0$ the same vanishings for $j\ge2$ give the surjection.
For $k\gg0$ relative ampleness over $U$ gives global generation of
$\mathcal F(kA)$. By the surjections its generators come from
sections of $\mathcal F$ multiplied by monomials in the $x_i$.
Hence $\mathcal F$ is globally generated, giving the desired $h$.
\end{proof}

For the next two lemmas work on a geometric fiber of characteristic
$p$ and fix $w\in\Sigma$ with $I_w=\mathcal O_{B,w}$. Permute the
coordinates so that
$w=[w_1:\cdots:w_{n-1}:1]$ and put
\[
 \begin{gathered}
 t=x_n,\qquad y_i=x_i/t-w_i,\qquad u=f/t^d,\\
 R=\mathcal O_{B,w},\qquad \mathfrak m_w=(t,y_1,\ldots,y_{n-1}).
 \end{gathered}
\]
Here $E=(t=0)$ and $H=(u=0)$. Put $N_p=\lfloor p/3\rfloor$.
Using $Q'\subseteq F_{B*}Q$, define the jet map
\[
 \operatorname{ev}_w\colon H^0(B^{(1)},Q')
 \longrightarrow R/\mathfrak m_w^{N_p},
 \qquad s\longmapsto b\bmod\mathfrak m_w^{N_p},
\]
where the image of $s_{w^{(1)}}$ in $(F_{B*}Q)_{w^{(1)}}$ is
represented by $t^{-p}u^{-p}b$ in $Q_w$.

\begin{lemma}[Vanishing on jets]\label{lem:jet-vanishing}
For all sufficiently large $p$, the map $\operatorname{ev}_w$ is well
defined and $\operatorname{ev}_w\circ\Phi_0=0$.
\end{lemma}
\begin{proof}
Since $I_w=\mathcal O_{B,w}$, we have
$Q_w=t^{-p}u^{-p}R/t^{-p}R\simeq R/(u^p)$.
Thus the jet is independent of the representative, as
$u^p\in\mathfrak m_w^{N_p}$.

Put $e=t^{-n}dx$, so $e^{-1}t^{-p}$ generates $\mathcal L_p$.
Recall that $(M^0)_j=\mathcal H^0(C_j)$. For $v\in\mathcal H^0(C_j)_w$
with $j\le p-1$, multiplication by $z^{p-1-j}$ carries $v$ to
degree $p-1$. Define $Z_v\in R/(u^p)$ by
\[
 \mathcal H^0(\Phi)\bigl((vz^{p-1-j})\otimes(e^{-1}t^{-p})\bigr)
 =Z_v\,t^{-p}u^{-p}\pmod{t^{-p}R}.
\]

After inverting $t$, Lemma~\ref{lem:pole-transfer} represents $v$
by $\rho e$ modulo regular forms with $u^{j+1}\rho$ regular, and
$z$ acts by inclusion of pole spaces. By
Proposition~\ref{prop:comparison}(i) the twist leaves $t^{-p}\rho$,
so $Z_v=u^p\rho\bmod u^p$. Thus $u^{j+1}Z_v=0$ after inverting $t$,
hence also in $R/(u^p)$ since $t$ acts injectively on $Q_w$ by
Lemma~\ref{lem:pole-target}.
Cancelling $u^{j+1}$ in $R$ gives
\[
 Z_v\in (u^{p-1-j})/(u^p).
\]

The same injectivity extends the right action formulas from
$t\ne0$ to $R/(u^p)$. We have $Z_{va}=aZ_v$ for $a\in R$ and,
for $j<p-1$ and a logarithmic vector field $\delta$,
\[
 Z_{vz}=Z_v,\qquad
 Z_{v(z\delta)}=-\delta Z_v-(\operatorname{div}_e\delta)Z_v .
\]
Indeed the action on $\rho e$ is $-\mathcal L_\delta(\rho e)$ and
$\delta(u^p)=0$. The divergence defined by
$\mathcal L_\delta e=(\operatorname{div}_e\delta)e$ is regular
since $e=\pm(dt/t)\wedge dy_1\wedge\cdots\wedge dy_{n-1}$.

Since $w\in\Sigma$, the restriction
$u(0,y)=f_d(w_1+y_1,\ldots,w_{n-1}+y_{n-1},1)$ has order at least two.
The only possible linear term of $u$ is therefore a multiple of $t$.
In $\widehat R=k[[t,y_1,\ldots,y_{n-1}]]$ give $t^a y^\beta$ weight
$2a+|\beta|$. Then $u$ has weight at least two, while a logarithmic
derivative lowers weight by at most one, as seen on
$t\partial_t,\partial_{y_i}$.

By Lemma~\ref{lem:boundary-specialization}, $M^0_w$ has homogeneous
right generators $b$ of degrees $j_b\le J$ with $J$ independent of
the fiber. Divisibility by $u^{p-1-j_b}$ gives $Z_b$ weight at
least $2(p-1-j_b)$. To reach degree $p-1$ from $b$ we apply at most
$p-1-j_b$ logarithmic derivatives. Functions and $z$ do not lower
weight. Thus every $Z_v$ in degree $p-1$ has weight at least $p-1-J$.
This bound is independent of the representative since $u^p$ has
weight at least $2p$. Since $2a+|\beta|\le2(a+|\beta|)$,
the ordinary order is at least $(p-1-J)/2\ge N_p$ for large $p$.
Completion preserves the jet quotient.

At $j=p-1$ the inputs above exhaust the twisted stalk. Since
$\Phi_0$ factors through $H^0(\mathcal H^0(\Phi))$ by naturality
of the edge map, the vanishing follows.
\end{proof}

\begin{lemma}[Surjectivity on jets]\label{lem:yau-strict-jets}
Suppose $Q'=F_{B*}Q$ and some $h\in H^0(B,I((d-2)A))$ satisfies
$h(w)\ne0$. Then $\operatorname{ev}_w$ is surjective.
\end{lemma}
\begin{proof}
We use $H-A=b^*X+(d-2)A+A$, reserving the last summand for
monomials that prescribe the jets.
For $r\ge0$ and $\beta\in\mathbb Z_{\ge0}^{n-1}$ with $r+|\beta|<N_p$,
put
\[
 P_{r,\beta}=x_n^{p+r-|\beta|}\prod_{i<n}(x_i-w_ix_n)^{\beta_i}.
\]
This polynomial vanishes to order $p+r$ at $o$, so it defines
a section of $\mathcal O_B(pA)$. In our chart it is
$t^{p+r}y^\beta$. Since
$h^p\in H^0(B,I^{[p]}(p(d-2)A))$,
$P_{r,\beta}h^pf^{-p}$ is a section of $I^{[p]}(p(H-A))$ and
defines a section of $Q$. Since $Q'=F_{B*}Q$, this gives a section
of $Q'$ on $B^{(1)}$.

Write $h=t^{d-2}a$ with $a\in R^\times$ since $h(w)\ne0$.
Substitution of $f=t^du$ gives
$\operatorname{ev}_w([P_{r,\beta}h^pf^{-p}])=a^pt^ry^\beta$
modulo $\mathfrak m_w^{N_p}$. These jets form a basis since the
monomials $t^ry^\beta$ do and $a^p$ is a unit.
\end{proof}

\ifdim\dimexpr\pagegoal-\pagetotal\relax<6\baselineskip\newpage\fi
\begin{proposition}[Finiteness of the singular directions]\label{prop:finite-directions}
If equality holds in \eqref{eq:main}, then $\dim\Sigma\le0$.
\end{proposition}
\begin{proof}
Suppose $\dim\Sigma>0$. Lemma~\ref{lem:equality-defects} gives
\eqref{eq:vanish-equality}. Choose $w,h$ by Lemma~\ref{lem:jet-section}
and spread them out over a finitely generated extension of $\Lambda$
in $\mathbb C$. After localization as in the proof of Lemma~\ref{lem:geometric-specialization},
the new base maps smoothly onto an open of $\operatorname{Spec}\mathbb Z$
containing all sufficiently large primes. We may arrange that
$w\in\Sigma$, $I_w=\mathcal O_{B,w}$ and $h(w)\ne0$ on every geometric
fiber. The finitely many sheaves $G_{a,n}$ vanish on the generic
fiber by Lemma~\ref{lem:jet-section}. Their supports lie over the
exceptional divisor and are proper over the base. Removing their
closed images makes all $G_{a,n}$ zero. Thus $Q'=F_{B*}Q$ by
\eqref{target} and the definition at integral weights.

By Lemmas~\ref{lem:jet-vanishing} and~\ref{lem:yau-strict-jets},
$\operatorname{ev}_w$ induces a surjection
$\operatorname{coker}\Phi_0\twoheadrightarrow R/\mathfrak m_w^{N_p}$.
Hence on each geometric fiber of the enlarged model for $p\gg0$,
\[
 D_p\ge\binom{N_p+n-1}n\ge cp^n,\qquad c=\frac1{4^n n!},
\]
since $N_p\ge p/4$. Composing the geometric point with the map
to the original base gives the same fiber, on which \eqref{eq:dp}
gives $D_p=O(p^{n-1})$. This is impossible for arbitrarily large $p$.
\end{proof}

\subsection{Isolated singular directions and proof of Theorem~\ref{main}}\label{subsec:finite}

We return to $\mathbb C$ and compute $\Delta_\mu$ and $P_n$ for finite $\Sigma$.
For $w\in\Sigma$ let $h_w$ be a local equation of $H$ in $B$
and $q_w=h_w|_E$ the equation of $V(f_d)$ in $E$.
Set $\mu(h_w)=p_g(h_w)=0$ at a smooth point of $H$.

\begin{lemma}[The two excesses on the first blowup]\label{lem:two-excesses}
If $\Sigma$ is finite, then $\operatorname{Sing}H\subseteq\Sigma$ and
\[
 \Delta_\mu=\sum_{w\in\Sigma}\bigl(\mu(q_w)+\mu(h_w)\bigr),
 \qquad P_n=\sum_{w\in\Sigma}p_g(h_w).
\]
\end{lemma}
\begin{proof}
The strict transform $H$ is smooth off $E$. At each point of
$H\cap E$ a local equation of $H$ restricts to one of $V(f_d)$
on $E$. Thus a singular point of $H$ belongs to $\Sigma$.
The first identity is the blowup formula of
Melle-Hern\'andez \cite[Theorem~2]{MH}.

For the second, Lemma~\ref{lem:yau-sectional-defects} gives
$P_n=h^0(F_{0,n})$, where $F_{0,n}=\omega_H/\nu_*\omega_Y$.
By the same lemma the trace image is independent of the resolution,
so we may choose one that is an
isomorphism over the smooth locus of $H$. Thus $F_{0,n}$ is supported on the
finite set $\operatorname{Sing}H$. Its length at each $w$ is
$p_g(h_w)$ by \eqref{eq:tracelength}. Summing gives the result.
\end{proof}

\ifdim\dimexpr\pagegoal-\pagetotal\relax<10\baselineskip\newpage\fi
\begin{proposition}[Contribution of isolated directions]\label{prop:isolated-directions}
If $\Sigma$ is finite, then
\[
 \Delta_\mu-n!P_n\ \ge\ \sum_{w\in\Sigma}\mu(q_w),
\]
with equality if and only if $H$ is smooth.
\end{proposition}
\begin{proof}
By Lemma~\ref{lem:two-excesses} the difference is
\[
 \sum_{w\in\operatorname{Sing}H}\bigl(\mu(h_w)-n!p_g(h_w)\bigr).
\]
Each $h_w$ in this sum defines an isolated hypersurface singularity
in $n$ variables. If $e\ge2$ is its multiplicity, retaining the
leading term of Theorem~\ref{cor:sectional} for $h_w$ gives
\[
 \mu(h_w)-n!p_g(h_w)\ge(e-1)^n-n!\binom en>0
\]
by the arithmetic mean estimate in the proof of
Corollary~\ref{cor:spectral}. Thus the sum
is nonnegative and vanishes exactly when it is empty.
\end{proof}

\ifdim\dimexpr\pagegoal-\pagetotal\relax<13\baselineskip\newpage\fi
\begin{proof}[Proof of Theorem~\ref{main}]
By Theorem~\ref{cor:sectional} and the nonnegativity of all $P_j$,
\[
 \Delta_\mu-n!P_n\ge\sum_{i=1}^{n-2}c_{n,i}P_{n-i}\ge0 .
\]
Suppose equality holds in \eqref{eq:main}. Then $\Sigma$ is finite by
Proposition~\ref{prop:finite-directions}, so Proposition~\ref{prop:isolated-directions} gives
\[
 0=\Delta_\mu-n!P_n\ge\sum_{w\in\Sigma}\mu(q_w).
\]
Since $\mu(q_w)>0$ for every $w\in\Sigma$, we have
$\Sigma=\varnothing$. Thus $V(f_d)$ is smooth as a scheme.
Conversely, if $V(f_d)$ is smooth, both sums in
Lemma~\ref{lem:two-excesses} are empty, so $\Delta_\mu=P_n=0$.
\end{proof}

\end{document}